\documentclass[preprint,11pt,a4paper,nonatbib]{elsarticle}
\usepackage{setspace}
\usepackage[T1]{fontenc}
\usepackage{graphicx}
\usepackage{parskip}
\usepackage{enumitem}
\usepackage{todonotes}
\usepackage{booktabs}
\usepackage{longtable}
\usepackage{pdflscape}
\usepackage{multirow}
\usepackage{caption}
\usepackage{subcaption}
\usepackage{amsmath}
\usepackage{amssymb}
\usepackage{amsthm}
\usepackage{tikz}           %
\usetikzlibrary{calc}
\usepackage{pgfplots}       %
\pgfplotsset{compat=1.18}   %
\usepgfplotslibrary{groupplots}
\definecolor{okorange}{HTML}{E69F00}
\definecolor{okgreen}{HTML}{009E73}
\newcommand{\runtimecsv}[1]{computational_experiment/results_knapsack_plot-#1.csv}
\pgfplotsset{
	runtime panel/.style={
		width=4.6cm, height=4.3cm, ymode=log, ytickten={-3,...,5}, yminorticks=false, tick pos=left,
		xmin=1.5, xmax=10.5, xtick={2,4,...,10}, minor xtick={3,5,...,9}, xlabel={$n$},
		grid=major, major grid style={gray!25},
		tick label style={font=\scriptsize}, label style={font=\small}, title style={font=\small},
		table/col sep=comma, unbounded coords=jump, line width=0.8pt, mark size=1.6pt,
		legend style={font=\footnotesize, draw=none, /tikz/every even column/.append style={column sep=0.8em}},
	},
	select N/.style={restrict expr to domain={\thisrow{logN}}{#1:#1}},
	failed runs/.style={only marks, mark=x, mark size=3pt, line width=1pt, red!70!black,
		restrict expr to domain={\thisrow{failed}*\thisrow{logN}}{#1:#1}, table/y expr={3e4}},
}
\usepackage{units} 			%
\usepackage{eurosym}		%
\usepackage{csquotes} 		%
\usepackage[nocomma, short]{optidef}
\usepackage{algorithm}
\usepackage{algpseudocode}
\algtext*{EndIf}
\algtext*{EndWhile}

\usepackage{needspace}
\usepackage{url}			%

\makeatletter\let\c@author\relax\makeatother %
\usepackage[backend=biber,style=apa]{biblatex}
\let\cite\parencite
\appto{\bibsetup}{\emergencystretch=2em}

\usepackage{xr-hyper}
\usepackage{xcolor}
\definecolor{darkblue}{rgb}{0,0,0.75} %
\usepackage[
colorlinks=true,
citecolor=darkblue,
linkcolor=black,
urlcolor=darkblue
]{hyperref}

\theoremstyle{plain}
\newtheorem{theorem}{Theorem}
\newtheorem{proposition}{Proposition}
\newtheorem{corollary}{Corollary}

\newtheorem{definition}{Definition}
\theoremstyle{remark}
\newtheorem{example}{Example}
\newtheorem{remark}{Remark}

\newcommand{\xinX}{x\in\mathcal{X}}

\newcommand{\xiinU}{\xi\in\mathcal{U}}

\newcommand{\fxxi}{f(x, \xi)}

\newcommand{\regxxi}{\reg(x,\xi)}

\newcommand{\fstarxi}{f^{*}(\xi)}
\newcommand{\fstar}[1]{f^{*}(#1)}

\newcommand{\scriptRR}{\mathcal{R}\mathcal{R}(\UU)}
\newcommand{\scriptRRU}[1]{\mathcal{R}\mathcal{R}(#1)}
\newcommand{\scriptRRrel}{\mathcal{R}\mathcal{R}_{\operatorname{rel}}(\UU)}
\newcommand{\scriptRRrelU}[1]{\mathcal{R}\mathcal{R}_{\operatorname{rel}}(#1)}

\newcommand{\ie}{i.\,e.,~}
\newcommand{\Eg}{E.\,g.,~}
\newcommand{\eg}{e.\,g.,~}
\newcommand{\cf}{cf.~}

\DeclareMathOperator{\reg}{reg}
\DeclareMathOperator*{\conv}{conv}
\DeclareMathOperator{\ext}{ext}

\newcommand{\NN}{\mathbb{N}}
\newcommand{\RR}{\mathbb{R}}

\newcommand{\PP}{\mathcal{P}}
\newcommand{\XX}{\mathcal{X}} 
\newcommand{\UU}{\mathcal{U}}
 
\newcommand{\VV}{\mathcal{V}}

\theoremstyle{plain}
\newtheorem{assumption}{Assumption}

\setlist[enumerate,1]{label=(\roman*), ref=\roman*}

\usepackage{etoolbox}
\makeatletter
\patchcmd{\pprintMaketitle}{\vskip36pt}{\vskip20pt}{}{\PackageError{patch}{pprintMaketitle patch failed}{}}
\makeatother
\journal{European Journal of Operational Research}

\begin{document}

\begin{frontmatter}

\title{Exact transformation of uncertainty sets for minmax regret robust optimization}

\author[itwm,rptu]{Yannick Becker\corref{cor1}}
\ead{yannick.becker@math.rptu.de}
\author[itwm]{Pascal Halffmann}
\author[itwm,rptu]{Anita Schöbel}
\cortext[cor1]{Corresponding author}

\affiliation[itwm]{organization={Fraunhofer Institute for Industrial Mathematics ITWM},
	addressline={Fraunhofer-Platz 1},
	postcode={67663},
	city={Kaiserslautern},
	country={Germany}}
\affiliation[rptu]{organization={RPTU University of Kaiserslautern-Landau},
	addressline={Erwin-Schrödinger-Straße 52},
	postcode={67663},
	city={Kaiserslautern},
	country={Germany}}

\begin{abstract}
Minmax regret robust optimization is a framework for making decisions under uncertainty.
It minimizes the maximum deviation from the best achievable value in each scenario.
These formulations often lead to semi-infinite or nested minmax problems, which are computationally challenging.
We study exact transformations of the uncertainty set, which simplify these structures without loss of information.
Our findings do not require any geometric assumptions about the objective function in the decision space.
Under affine uncertainty, we present two such transformations.
First, the convex hull of a finite set of scenarios can be reduced to this finite set.
Second, an arbitrary uncertainty set can be replaced by its convex hull, which we refer to as convexification.
We prove that both transformations preserve the optimal value and the set of optimal solutions, and that they also apply to relative regret problems.
In a computational experiment on the minmax regret knapsack problem with profits driven by a linear factor model, we confirm that the reduction preserves the optimal solutions.
With up to one million scenarios and 100 items, it reduces the runtime by up to four orders of magnitude in low dimensions, and with our frame identification, it still pays off in dimensions where QuickHull fails.
\end{abstract}


\end{frontmatter}

\section{Introduction}
Optimization problems can often be simplified by exploiting specific structural properties. This is particularly relevant for applications where computational resources are limited. In practice, the goal is to formulate models that accurately reflect reality while remaining simple enough to be adaptable and manageable.
A key part of reflecting reality is the consideration of \textit{uncertainty}. While optimization under uncertainty is a broad term, covering everything from post-hoc sensitivity analysis \cite{Saltelli2008} to stochastic optimization \cite{Birge2011} and robust optimization \cite{BenTal2009, Bertsimas2011, Gabrel2014}, this paper focuses on the robust paradigm. Here, uncertainty is integrated directly into the decision-making process. Depending on the structure of an \textit{uncertainty set}, the resulting problem can quickly become hard to solve.

Traditional decision-making suffers from hidden input costs in practice: the process of parameter estimation.
\Eg portfolio managers put much effort into estimating expected returns, since returns are particularly sensitive to estimation errors \cite{Jorion1986}. 
While researchers extensively discuss \textit{estimation risk}, the input costs of time and resources spent on parameter estimation are often overlooked. 
Nobel laureate Daniel Kahneman, known for his work on decision-making under uncertainty, called that erroneous reasoning \textit{planning fallacy} \cite{Kahneman1982}. %
Using robust optimization techniques reduces the reliance on precise parameter estimation, thereby saving input costs which can be significantly higher than losses due to conservatism of robustness. 

Several criteria for evaluating decisions under uncertainty have been proposed within the robust optimization framework. 
\textit{Strict robustness} \cite{BenTal1998, BenTal2009} minimizes the worst-case objective value over all scenarios. 
However, it is often criticized for being overly conservative, as it misses covering good performances in other scenarios than the worst-case.
The \textit{minmax regret} criterion \cite{Kouvelis1997}, rooted in Savage's statistical decision theory \cite{Savage1954}, instead considers performances relative to some reference values. Precisely, it minimizes the worst-case deviation between the objective value of the decision and what could have been achieved if the scenario was known.
For practitioners, this has a psychological appeal: it captures the opportunity cost of a decision. 
Portfolio managers are not judged by absolute returns but by how much they fell short against competitors in the market \cite{Hauser2013, Rustem2000}. 
In combinatorial problems such as shortest path or assignment, a solution can be evaluated or reasoned not by its absolute cost but by how much it exceeds the best achievable outcome under a range of scenarios \cite{Aissi2009, Wu2018}.

Restoring the simplicity of the original problem by reducing the uncertainty set is a fundamental question in robust optimization. 
For strict robustness \cite{BenTal2009} and light robustness \cite{Schoebel2014}, this is well understood: an uncertainty set can be simplified to its boundaries or vertices under standard convexity assumptions. This also holds for recovery robustness under strong additional assumptions \cite{Carrizosa2017}. 
However, for the minmax regret formulation, a direct reduction is challenging, since it contains both the original objective value and, in negative terms, the optimal value that could have been achieved if the scenario was known. 
For interval uncertainty and linear objective functions, the worst-case regret is attained at an extreme scenario of the uncertainty box \parencite[cf.][Proposition~7]{Aissi2009}.
\textcite[Theorem~4.17]{Goerigk2024a} showed that for objective functions being linear in both the uncertainty and the decision space, the worst-case regret over a polytope is attained at an extreme point of the uncertainty set.
\textcite[Corollary~4.1]{Hauser2013} observed the same fact for the mean-variance model \cite{Markowitz1952}, where the variance and thus the objective function is not linear.
To the best of our knowledge, no general reduction result for minmax regret without any geometric assumption on the objective function in the decision space exists in the literature, even under affine uncertainty.

In this work, we study exact transformations of uncertainty sets for minmax regret robust optimization and present two such transformations.
First, a \emph{reduction to a finite set}: we prove that for objective functions being affine in the uncertainty and a polytopal uncertainty set, the worst-case regret is attained at a generator of the uncertainty set.
Second, a \emph{convexification}: we show that replacing an arbitrary uncertainty set by its convex hull does not affect the worst-case regret.
Combined, they yield a two-step reduction applicable to general, possibly non-convex uncertainty sets.
Crucially, both transformations are \emph{exact}: they preserve both the optimal value and every optimal solution of the minmax regret robust problem.
Finally, we illustrate the reduction computationally for the minmax regret knapsack problem with discrete uncertainty, where we compute the extreme points with QuickHull and with an exact, a superset and an approximate frame identification based on \textcite{Damle2017} and \textcite{Dula1996}.

\subsection{Optimization under uncertainty}
We define the \textit{uncertain problem} for a given uncertainty set $\UU\subseteq\RR^M$ as a parameterized family of optimization problems
\begin{align*}
	\PP(\UU)\coloneq (\PP(\xi), \xi \in \UU)
\end{align*}
where, for each \textit{scenario} $\xiinU$, $\PP(\xi)$ is given by
\begin{align*}
	\PP(\xi)\colon\quad f^*(\xi) \coloneq \inf_{x \in \XX} f(x, \xi)
\end{align*}
with objective function $f\colon \RR^n \times \UU \rightarrow \RR$ and feasible set $\XX \subseteq \RR^n$. 
The uncertain problem $\PP(\UU)$ only considers scenarios $\xiinU$.

As is standard in robust optimization \parencite[cf.][]{BenTal1998,Kouvelis1997}, we assume that the uncertainty only enters the objective function $f$.
We further make the following assumption throughout this work:
\begin{assumption}
\label{ass:intro}
\normalfont
Let $\PP(\xi)$ be feasible for every $\xiinU$ and bounded from below:
	\begin{enumerate}[label=(\roman*), ref=\theassumption(\roman*)]
		\item \label{ass:intro-1} $\XX\neq\emptyset$,
		\item \label{ass:intro-2} $f^*(\xi) > -\infty$ for all $\xi \in \UU$.
	\end{enumerate}
\end{assumption}
Assumption~\ref{ass:intro-1} is made for most robustness concepts, as it ensures that we can find a feasible decision for every scenario. Counterexamples are light robustness \cite{Schoebel2014} or recovery robustness \cite{Carrizosa2017}. 
Assumption~\ref{ass:intro-2} is essential for the well-definedness of regrets. 
We impose no structural assumptions on $f(\cdot,\xi)$ for fixed $\xi$. 
All further assumptions on $f$ throughout this work concern solely its behavior in the uncertainty argument $\xi$.

\begin{definition} 
\normalfont
We say that $f$ has \textit{affine uncertainty} if, for any fixed $\xinX$, $f_x \coloneq f(x, \cdot)$ is defined on $\conv(\UU)$ and $f_x \colon \conv(\UU) \rightarrow \RR$ is affine.
\end{definition}

It is known that the supremum of a convex function over a polytope is attained at one of its vertices \parencite[cf.][Theorem~32.2]{Rockafellar1970}. %
Proposition~\ref{prop:quasiconv-polytope} below generalizes this result to the case of a quasiconvex function over the convex hull of the uncertainty set $\UU$. 
Recall that $G$ is quasiconvex if all its sublevel sets $\{\xi \mid G(\xi)\leq\gamma\}$, $\gamma\in\RR$, are convex, or equivalently, if $G(\lambda\xi+(1-\lambda)\xi')\leq\max\{G(\xi),G(\xi')\}$ for all $\xi,\xi'$ and $\lambda\in[0,1]$. In particular, every convex function is quasiconvex, but not vice versa \parencite[cf.][Section~3.4]{Boyd2004}. %
To see the claim, note that any element of $\conv(\UU)$ can be expressed as a convex combination of finitely many elements from the generating set $\UU$, where $\UU$ does not have to be finite, and that by induction $G\big(\sum_{i}\lambda_i\xi^i\big)\leq\max_i G(\xi^i)$ for such a convex combination.

\begin{proposition}
\normalfont
\label{prop:quasiconv-polytope}
If $G\colon \conv(\UU) \rightarrow \RR$ is quasiconvex, in particular if $G$ is convex, then
\[
\sup_{\xi'\in\conv(\UU)} G(\xi') = \sup_{\xi\in\UU} G(\xi).
\]
\end{proposition}

Further, the pointwise supremum of convex functions itself is convex \parencite[cf.][Theorem~5.5]{Rockafellar1970}. %
The same holds for the pointwise infimum of concave functions.
Affine uncertainty, as assumed throughout this paper, is a special case.
Since \textcite{Rockafellar1970} considers extended real-valued functions, this result does not ensure finiteness of the infimum.
In Proposition~\ref{prop:fstar-konkav}, we therefore complement it by showing that, under Assumption~\ref{ass:intro}, the pointwise infimum is real-valued on $\conv(\UU)$.

\begin{proposition}
\label{prop:fstar-konkav}
\normalfont
If $f$ has \textit{affine uncertainty}, then the lower envelope $f^*$ is real-valued and concave on $\conv(\UU)$.
\end{proposition}
\begin{proof}
	Concavity of $f^*$ follows from \textcite[Theorem~5.5]{Rockafellar1970} applied to the convex functions $-f_x$, $\xinX$, since $f^* = -\sup_{\xinX}(-f_x)$.
	It remains to show that $f^*$ is real-valued.
	By Assumption~\ref{ass:intro-1}, there exists some $\xinX$, and hence $f^*(\xi')\leq f_x(\xi')<\infty$ for all $\xi'\in\conv(\UU)$.
	Moreover, any $\xi'\in\conv(\UU)$ can be written as $\xi'=\sum_{i=1}^k\lambda_i\xi^i$ with $\xi^1,\ldots,\xi^k\in\UU$, $\lambda_i\geq0$ and $\sum_{i=1}^k\lambda_i=1$.
	By concavity and Assumption~\ref{ass:intro-2}, $f^*(\xi')\geq\sum_{i=1}^k\lambda_i f^*(\xi^i)>-\infty$.
\end{proof}

Depending on the context, $f^*$ denotes the function $\xi \mapsto f^*(\xi)$ or its value for a fixed $\xi$.
Proposition~\ref{prop:fstar-konkav} in fact holds under the weaker assumption that, for any fixed $\xinX$, $f_x$ is concave in $\xi$.
Conversely, $f^*$ can be concave even if not all $f_x$, $\xinX$, are concave, \cf Example~\ref{S-ex:concave-uncertainty-2} of the supplementary material.
In practical applications, however, the assumption of concave or affine uncertainty is often reasonable, so we consider it a useful property for this work.
Example~\ref{ex:concave-uncertainty} illustrates Proposition~\ref{prop:fstar-konkav}.

\begin{example}
	\label{ex:concave-uncertainty}
\normalfont
Consider a measurement process where the coefficients $3$ and $2$ are subject to a common systematic calibration error, denoted by $\xi$. The objective function is given by $f\colon \RR \times \UU \rightarrow \RR$ with $f(x,\xi) = (3+\xi)x^2 - (2+\xi)x + 1$.
We choose $f$ to be quadratic and convex in $x$, similar to the mean-variance model in \textcite{Hauser2013}, as this allows for a simple visualization.
We come back to this example throughout this work.
Yet our results also apply if neither $f(\cdot,\xi)$ nor $\XX$ is convex.

For any fixed $x\in\RR$, we express $f_x\colon \UU \rightarrow \RR$ as
\begin{align*}
	f_x(\xi) = \xi\underbrace{(x^2-x)}_{\text{const.}} + \underbrace{3x^2-2x+1}_{\text{const.}},
\end{align*}
which is affine (and thus concave) on $\RR$, independent of the choice of $\UU$.
According to Proposition~\ref{prop:fstar-konkav}, the lower envelope $f^*$ with feasible set $\XX = \RR$ is concave, provided that $\UU\subseteq\RR_{>-3}$ such that Assumption~\ref{ass:intro-2} holds.
For $\xi\leq-3$, we have $f^*(\xi)=-\infty$.
We now verify this directly by explicit computation, illustrating Proposition~\ref{prop:fstar-konkav}.

\pgfplotsset{compat=1.18}

\begin{figure}[b]
	\centering
	\begin{tikzpicture}
		\begin{axis}[
			axis lines = middle,
			xlabel = {$\xi$},
			ylabel = {},
			domain = -2.9:1,
			xmin = -3, xmax = 1,
			ymin = 0.0, ymax = 1.5,
			samples = 200,
			width=12.5cm, height=5cm,
    		]
			\foreach \xval in {-1.4, -1.2, -1.0, -0.8, -0.6, -0.4, -0.2, 0, 0.2, 0.4, 0.6} {
				\addplot[darkblue, opacity=0.6, thin, domain=-2.9:1, forget plot] 
                    { (3+x)*(\xval)^2 - (2+x)*(\xval) + 1 };
			}
			\addplot[red!90!black, ultra thick, domain=-2.99:1]
                {1 - (x+2)^2 / (4*(x+3))};
		\end{axis}
	\end{tikzpicture}
	\caption{The concave lower envelope $f^*$ (red) and several supporting lines $f_x(\cdot)$ for fixed $x$ (blue). As $x$ varies, the corresponding lines $f_x$ represent different supporting hyperplanes that collectively form the strictly concave function $f^*$.}
	\label{fig:envelope}
\end{figure}
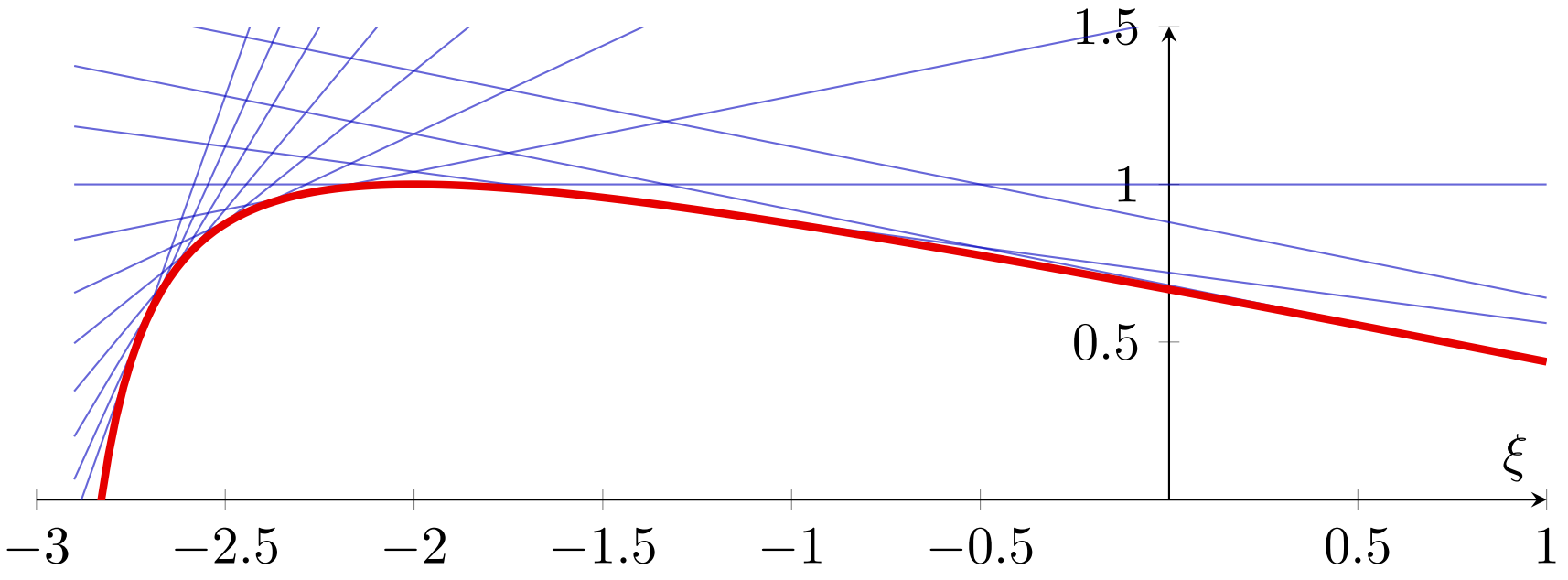

\needspace{3\baselineskip}%
On $\RR_{>-3}$, the first-order condition $2(3+\xi)x - (2+\xi) = 0$ yields the unique minimizer $x^*(\xi) = (2+\xi)/\bigl(2(3+\xi)\bigr)$ and hence
\begin{equation*}
	f^*(\xi) = f(x^*(\xi), \xi) = 1 - \frac{(2+\xi)^2}{4(3+\xi)},
\end{equation*}
which is exactly the lower envelope of the family of affine functions $\{f_x\}_{x \in \RR}$, see Fig.~\ref{fig:envelope}.
Since $\partial^2 f^*/\partial \xi^2 = -1/\bigl(2(3+\xi)^3\bigr) < 0$, $f^*$ is strictly concave.
\end{example}

\subsection{Regret robustness}

\textit{Minmax regret robust optimization} \cite{Kouvelis1997} has been widely investigated in recent years \parencite[e.\,g.,][]{Aissi2009, Goerigk2023, Simoes2018}. 
Central for every robust optimization variant is its respective robust counterpart, which transforms the underlying parametric problem into a single optimization problem, thereby defining what is considered an optimal solution.
We define the \textit{regret robust counterpart} as follows:
\begin{align*}
	\scriptRR\colon \quad & \inf\ \sup_{\xiinU}\ \reg(x,\xi) \\
	& \text{s.t.}\ \xinX
\end{align*}
where 
\begin{align*}
	\reg(x,\xi) \coloneq f(x,\xi) - \fstarxi
\end{align*}
quantifies the \textit{regret} of a decision $\xinX$ under scenario $\xiinU$. 
We call an optimal solution of $\scriptRR$ a \textit{regret robust solution}.
Note that for the regret to be well-defined, it suffices to ensure that the reference value $\fstarxi$ is finite for all $\xiinU$. 
We therefore only assume boundedness from below explicitly, \cf Assumption~\ref{ass:intro-2}, but not the existence of a minimizer of $\PP(\xi)$ for every $\xiinU$. 
As a special case, consider $\fstarxi = 0$ for all $\xiinU$ which leads to $\reg(x,\xi) = f(x,\xi)$ and thus $\scriptRR$ is the strict robust counterpart.

\begin{remark}
We use the supremum and infimum in $\scriptRR$, since a worst-case scenario need not be attained if $\UU$ is not compact or $\reg(x,\cdot)$ is not continuous, and an optimal decision need not exist in general.
\end{remark}

\needspace{2\baselineskip}%
If the scales across scenarios vary significantly, the regret as defined above in absolute terms may not remain suitable.
Assuming $\fstarxi > 0$ for all $\xiinU$, we alternatively define the \textit{relative regret robust counterpart} \parencite[cf.][]{Kouvelis1997,Hauser2013}:
\begin{align*}
	\scriptRRrel\colon \quad & \inf\ \sup_{\xiinU}\ \reg_{\operatorname{rel}}(x,\xi) \\
	& \text{s.t.}\ \xinX
\end{align*}
where
\begin{align*}
	\reg_{\operatorname{rel}}(x,\xi) \coloneq \frac{f(x,\xi) - \fstarxi}{\fstarxi}
\end{align*}
is the \textit{relative regret} of a decision $\xinX$ under scenario $\xiinU$.

Besides avoiding division by zero, the assumption $f^*>0$ ensures that the relative regret remains a meaningful penalty measure. 
If $f^*$ were allowed to change signs, the interpretability of the ratio would vanish. 
If there were an $\xiinU$ with ${\fstarxi<0}$ (\eg representing a profit), a positive deviation $\fxxi-\fstarxi>0$ would result in a negative relative regret, falsely implying a benefit where a loss occurred. 

\begin{example}
	\label{ex:relative-regret}
	Consider a cost minimization problem with two scenarios $\xi^1,\xi^2\in\UU$: if $\fstar{\xi^1}=10$, a regret of $\reg(x,\xi^1)=10$ for some $x$ represents a $100\%$ cost increase, which is significant. 
	However, if $\fstar{\xi^2}=1000$, the same absolute deviation of $\reg(x,\xi^2)=10$ is negligible (cost increase is $1\%$). 
	Relative regret accounts for this by normalizing the deviation, providing a more consistent measure of performance across the uncertainty set.
\end{example}

\section{Reduction result for polytopal uncertainty}\label{sec:polytopes} %
A particularly tractable class is given by \textit{polytopal uncertainty sets}, which are defined as the convex hull of finitely many scenarios:
\begin{align*}
	\UU \coloneq \conv\{\xi^1,\ldots,\xi^N\} \subseteq \RR^M.
\end{align*}

\begin{assumption}
\label{ass:polytopes}
\normalfont
$\UU$ is polytopal and $f$ has affine uncertainty.
\end{assumption}

\needspace{6\baselineskip}%
\begin{theorem}
\normalfont
\label{th:polytopes}
	Let $\xinX$ be fixed.
	\begin{enumerate}[label=(\roman*), ref=\thetheorem(\roman*)]
		\item \label{th:polytopes-i}
		The worst-case regret is attained at one of the generators $\xi^1,\ldots,\xi^N$:
		\begin{align*}
			\sup_{\xiinU} \regxxi = \max_{i=1,\ldots,N} \reg(x,\xi^i).
		\end{align*}
		\item \label{th:polytopes-ii}
		If $f^*>0$, the worst-case relative regret is attained at one of the generators $\xi^1,\ldots,\xi^N$:
	\begin{align*}
		\sup_{\xiinU} \reg_{\operatorname{rel}}(x,\xi) = \max_{i=1,\ldots,N} \reg_{\operatorname{rel}}(x,\xi^i).
	\end{align*}
	\end{enumerate}
\end{theorem}
\begin{proof}
	Fix $\xinX$. 
	\begin{enumerate}
		\item By Assumption~\ref{ass:polytopes} and Proposition~\ref{prop:fstar-konkav}, $f(x,\cdot)$ is affine and $f^*$ is concave. Hence,
	\begin{align*}
		\reg(x,\cdot)\colon \UU\rightarrow\RR, \quad \xi \mapsto \reg(x,\xi) = f(x, \xi) - f^*(\xi)
	\end{align*}
	is convex, and in particular quasiconvex.
	Applying Proposition~\ref{prop:quasiconv-polytope} to $\reg(x,\cdot)$ with generating set $\{\xi^1,\ldots,\xi^N\}$ yields
	\begin{align*}
		\sup_{\xiinU} \reg(x,\xi) = \sup_{i=1,\ldots,N} \reg(x,\xi^i).
	\end{align*}
	As the right-hand side is a maximum over finitely many $\xi^i\in\UU$, the supremum on the left-hand side is attained as well:
	\begin{align*}
		\max_{\xiinU} \reg(x,\xi) = \max_{i=1,\ldots,N} \reg(x,\xi^i).
	\end{align*}

	\item Let $f^*>0$.
	We show that all sublevel sets of $\reg_{\operatorname{rel}}(x,\cdot)$ are convex.
	As $f(x,\xi)\geq f^*(\xi)$, $\reg_{\operatorname{rel}}(x,\cdot)$ is nonnegative, so its sublevel sets for $\gamma<0$ are empty and thus convex.
	Fix $\gamma\geq 0$ and define
	\begin{align*}
		G_\gamma\colon\UU\rightarrow\RR, \quad \xi \mapsto G_\gamma(\xi) = f(x,\xi) - (1+\gamma) \cdot f^*(\xi).
	\end{align*}
	Since $f^*>0$, the following holds by construction for all $\xiinU$:
	\begin{align}
		\reg_{\operatorname{rel}}(x,\xi) \leq \gamma \iff G_\gamma(\xi) \leq 0. \label{eq:rel-reg-equiv}
	\end{align}
	The mapping $\xi\mapsto~-(1+\gamma) \cdot f^*(\xi)$ is convex, as $f^*$ is concave and $1+\gamma>0$.
	Together with $f(x,\cdot)$ being affine, $G_\gamma$ is convex, and hence its sublevel set $\{\xiinU \mid G_\gamma(\xi)\leq 0\}$ is convex.
	By \eqref{eq:rel-reg-equiv}, this set coincides with the sublevel set $\{\xiinU \mid \reg_{\operatorname{rel}}(x,\xi)\leq\gamma\}$.
	As $\gamma$ was arbitrary, all sublevel sets of $\reg_{\operatorname{rel}}(x,\cdot)$ are convex, \ie $\reg_{\operatorname{rel}}(x,\cdot)$ is quasiconvex.
	Applying Proposition~\ref{prop:quasiconv-polytope} to the quasiconvex function $\reg_{\operatorname{rel}}(x,\cdot)$ with generating set $\{\xi^1,\ldots,\xi^N\}$ yields
	\begin{align*}
		\sup_{\xiinU}\reg_{\operatorname{rel}}(x,\xi) = \sup_{i=1,\ldots,N}\reg_{\operatorname{rel}}(x,\xi^i).
	\end{align*}
	As in (i), both sides are maxima:
	\begin{equation*}
		\max_{\xiinU} \reg_{\operatorname{rel}}(x,\xi) = \max_{i=1,\ldots,N} \reg_{\operatorname{rel}}(x,\xi^i). \qedhere
	\end{equation*}
	\end{enumerate}
\end{proof}

\begin{remark}
In contrast to the regret, which is convex in $\xiinU$ under affine uncertainty of $f$, the relative regret $\reg_{\operatorname{rel}}(x,\cdot)$ is quasiconvex but need not be convex.
For instance, let $\XX=\{x_1,x_2\}$, $\UU=[0,1]=\conv\{0,1\}$, $f(x_1,\xi)=1+\xi$ and $f(x_2,\xi)=1+2\xi$.
Then $f$ has affine uncertainty, $f^*(\xi)=1+\xi>0$, and
\begin{align*}
	\reg_{\operatorname{rel}}(x_2,\xi) = \frac{f(x_2,\xi)-f^*(\xi)}{f^*(\xi)} = \frac{\xi}{1+\xi} %
\end{align*}
is strictly concave on $\UU$, and hence not convex.
Nevertheless, its maximum is attained at the generator $\xi=1$, in accordance with Theorem~\ref{th:polytopes-ii}.
Quasiconvexity is thus the decisive property for the reduction to the generators.
\end{remark}

By Theorem~\ref{th:polytopes}, the worst-case (relative) regret over a polytope is a maximum attained at one of its generators. Hence, we can formulate the (relative) regret robust counterpart equivalently as a true minmax problem:
\begin{corollary}
\normalfont
\label{cor:polytopes-rr}
\begin{enumerate}
	\item $\scriptRR$ is identical to
	\begin{align*}
		\scriptRRU{\{\xi^1,\ldots,\xi^N\}}\colon \quad & \inf\ \max_{i=1,\ldots,N} \reg(x,\xi^i) \\
		& \text{s.t.}\ \xinX.
	\end{align*}
	\item If $f^*>0$, then $\scriptRRrel$ and $\scriptRRrelU{\{\xi^1,\ldots,\xi^N\}}$ are identical.
\end{enumerate}
\end{corollary}

To the best of our knowledge, existing regret reduction results assume polytopal uncertainty sets, $f$ to be linear or quadratic in $x$, and $\XX$ to be either finite \parencites[e.\,g.,][Proposition~7]{Aissi2009}[Theorem~4.17]{Goerigk2024a}, or convex \parencite[e.\,g.,][Corollary~4.1]{Hauser2013}.
Beyond that, our results have one major advantage: They apply even if the objective function $f$ has no geometric property in $x$ and the feasible set $\XX$ is arbitrary.
The following example illustrates that Theorem~\ref{th:polytopes} applies even if $\UU$ is no polytope and $\XX$ is not finite.

\begin{example}
	\label{ex:cartesian-product}
	Again, consider the measurement process from Example~\ref{ex:concave-uncertainty}. 
	It is described by $f\colon\RR\times\UU\to\RR$, ${f(x,\xi) = (3+\xi_1)x^2 - (2+\xi_2)x + 1}$, but now with two independent uncertainty sources: $\xi_1\in\{0,1\}$ represents an unknown binary fault state of the measurement device (\eg whether a latent sensor error is active or not), and $\xi_2\in[a,b]$ for some $a,b\in\RR$ with $0\leq a<b$ captures a continuous calibration drift in the linear coefficient.
	The uncertainty set $\UU =~\{0,1\} \times [a,b]$ can be expressed as the union of two polytopes: %
	\begin{align*}
		\UU = \underbrace{\conv\left\{\begin{pmatrix}0\\a\end{pmatrix},\begin{pmatrix}0\\b\end{pmatrix}\right\}}_{\eqcolon \UU_1} \cup \underbrace{\conv\left\{\begin{pmatrix}1\\a\end{pmatrix},\begin{pmatrix}1\\b\end{pmatrix}\right\}}_{\eqcolon \UU_2}.
	\end{align*}
	Fix $\xinX$. We cannot apply Theorem~\ref{th:polytopes} directly to $\UU$, since it is not a polytope. 
	Yet we can express the worst-case regret as 
	\begin{align*}
		\sup_{\xiinU}\reg(x,\xi)
		= \sup_{\xiinU_1\cup\UU_2}\reg(x,\xi) 
		= \max\left\{\sup_{\xiinU_1}\reg(x,\xi),\;\sup_{\xiinU_2}\reg(x,\xi)\right\}
	\end{align*}
	and apply Theorem~\ref{th:polytopes} to each of the two polytopes $\UU_1$ and $\UU_2$.

	As in Example~\ref{ex:concave-uncertainty} but now for $\xi = (\xi_1, \xi_2)^T \in\UU$, the lower envelope and its unique minimizer are
	\begin{align*}
		f^*(\xi)=1-\frac{(2+\xi_2)^2}{4(3+\xi_1)}, \qquad x^*(\xi)=\frac{2+\xi_2}{2(3+\xi_1)}.
	\end{align*}
	\needspace{3\baselineskip}%
	Now, $f$ is affine in $\UU_1$ and affine in $\UU_2$, since $f(x,\xi) =~x^2\xi_1 - x\xi_2 + (3x^2-2x+1)$ is affine in $(\xi_1,\xi_2)$ for fixed $x$.
	The regret is given by
	\begin{align*}
		\reg(x,\xi) = (3+\xi_1)\left(x - \frac{2+\xi_2}{2(3+\xi_1)}\right)^2.
	\end{align*}

	Using Theorem~\ref{th:polytopes} separately for $\UU_1$ and $\UU_2$, the worst-case regret is attained at one of the four generators of $\UU_1$ and $\UU_2$, so the regret robust counterpart $\mathcal{RR}_{a,b}(\UU)$ is equivalent to
	\begin{align*}
		\min_{x\in\RR} \quad \max\!\Biggl\{ &
		3\!\left(x-\dfrac{2+a}{6}\right)^{\!2},
		4\!\left(x-\dfrac{2+a}{8}\right)^{\!2}, \\
		& 3\!\left(x-\dfrac{2+b}{6}\right)^{\!2},
		4\!\left(x-\dfrac{2+b}{8}\right)^{\!2}
		\Biggr\}.
	\end{align*}
	For the rest of this example, let $a=0$ and $b=1$. %
	The optimal value of $\mathcal{RR}_{0,1}(\UU)$, \ie the minimum worst-case regret is attained at the intersection of the regrets of two generating scenarios: $\xi^{wc} \in \{(0,1)^T, (1,0)^T\}$, see Fig.~\ref{fig:example-polytopes}. 
	The regret robust solution and the optimal value are given by
	\begin{align*}
		x^{\mathcal{RR}_{0,1}(\UU)} = \frac{\sqrt{3}-1}{2} \approx 0.366, \quad 
		\reg(x^{\mathcal{RR}_{0,1}(\UU)},\xi^{wc}) = \frac{21-12\sqrt{3}}{4} \approx 0.054.
	\end{align*}
	Computational details are provided in Section~\ref{S-app:ex-cartesian}. 
	Fig.~\ref{fig:example-polytopes-cloud} illustrates the entire family of regret curves for all $\xi\in\UU$, and Fig.~\ref{fig:example-polytopes-regret} shows only the regrets of the four generator curves. 
	The black, bold upper envelopes of such regrets respectively are identical between both figures, confirming that the generators determine the worst-case regret.
	\begin{figure}[ht]
	\centering
	\begin{subfigure}[t]{0.46\textwidth}
		\centering
		\begin{tikzpicture}
			\begin{axis}[
				width=0.8\linewidth, height=1.0\linewidth,
				scale only axis,
				xlabel={$x$},
				xmin=0.08, xmax=0.65,
				ymin=-0.012, ymax=0.35,
				samples=150,
				axis lines=middle,
				ytick={0,0.1,0.2,0.3},
				tick label style={font=\small},
			]
				\foreach \t in {0,0.05,...,1.0} {
					\addplot[darkblue, very thin, forget plot, domain=0.08:0.65]
						{3*(x-(2+\t)/6)^2};
				}
				\foreach \t in {0,0.05,...,1.0} {
					\addplot[green!30!black, very thin, forget plot, domain=0.08:0.65]
						{4*(x-(2+\t)/8)^2};
				}
				\addplot[black, very thick, solid, domain=0.08:0.65]
					{max(max(3*(x-1/3)^2, 3*(x-1/2)^2), max(4*(x-1/4)^2, 4*(x-3/8)^2))};
				\addplot[black, thin, dashed, forget plot]
					coordinates {(0.3660, 0) (0.3660, 0.054)};
				\addplot[black, only marks, mark=*, mark size=1.8pt, forget plot]
					coordinates {(0.3660, 0.054)};
				\node[below, font=\small] at (axis cs:0.3660, -0.010) {$x^*$};
			\end{axis}
		\end{tikzpicture}
		\caption{All $\xi\in\UU$ (blue: $\UU_1$, green: $\UU_2$).}
		\label{fig:example-polytopes-cloud}
	\end{subfigure}
	\hfill
	\begin{subfigure}[t]{0.46\textwidth}
		\centering
		\begin{tikzpicture}
			\begin{axis}[
				width=0.8\linewidth, height=1.0\linewidth,
				scale only axis,
				xlabel={$x$},
				xmin=0.08, xmax=0.65,
				ymin=-0.012, ymax=0.35,
				samples=300,
				axis lines=middle,
				ytick={0,0.1,0.2,0.3},
				tick label style={font=\small},
			]
				\addplot[darkblue, thin, solid, domain=0.08:0.65]
					{3*(x-1/3)^2};
				\addplot[red!90!black, thin, solid, domain=0.08:0.65]
					{3*(x-1/2)^2};
				\addplot[green!30!black, thin, solid, domain=0.08:0.65]
					{4*(x-1/4)^2};
				\addplot[orange!80!black, thin, solid, domain=0.08:0.65]
					{4*(x-3/8)^2};
				\addplot[black, very thick, solid, domain=0.08:0.65]
					{max(max(3*(x-1/3)^2, 3*(x-1/2)^2), max(4*(x-1/4)^2, 4*(x-3/8)^2))};
				\addplot[black, thin, dashed, forget plot]
					coordinates {(0.3660, 0) (0.3660, 0.054)};
				\addplot[black, only marks, mark=*, mark size=1.8pt, forget plot]
					coordinates {(0.3660, 0.054)};
				\node[below, font=\small] at (axis cs:0.3660, -0.010) {$x^*$};
			\end{axis}
		\end{tikzpicture}
		\caption{Generators of $\UU$ (blue: $(0,0)^T$, red: $(0,1)^T$, green: $(1,0)^T$, orange: $(1,1)^T$).}
		\label{fig:example-polytopes-regret}
	\end{subfigure}
	\caption{Regrets $\reg(x,\xi)$ for Example~\ref{ex:cartesian-product} with $a=0$, $b=1$. The bold black curve in both figures is the worst-case regret $\sup_{\xi\in\UU}\reg(x,\xi)$, minimized at $x^{\mathcal{RR}_{0,1}(\UU)}$.}
	\label{fig:example-polytopes}
\end{figure}
\end{example}

In Example~\ref{ex:cartesian-product}, the uncertainty set was no polytope and yet, we were able to apply Theorem~\ref{th:polytopes} to the two polytopal components $\UU_1$ and $\UU_2$.
This observation can be generalized: whenever $\UU$ decomposes into finitely many polytopes, the worst-case (relative) regret over $\UU$ reduces to the worst-case (relative) regret over the generators of all these polytopes combined.

\begin{corollary}
\normalfont
\label{cor:union-polytopes}
Let $\UU = \UU_1\cup\cdots\cup\UU_m$ with $\UU_j = \conv\{\xi^{j,1},\ldots,\xi^{j,N_j}\}\subseteq\RR^M$ for $j=1,\ldots,m$, and fix $\xinX$. 
Assume that $f$ has affine uncertainty with respect to each $\UU_j$.

\begin{enumerate}
	\item The worst-case regret is attained at one of the generators of $\UU_1,\ldots,\UU_m$:
	\[
		\sup_{\xiinU} \reg(x,\xi) = \max_{j=1,\ldots,m}\ \max_{i=1,\ldots,N_j} \reg\big(x,\xi^{j,i}\big).
	\]
	Consequently, $\scriptRR$ is equivalent to
	\begin{align*}
		& \inf\ \max_{j=1,\ldots,m}\ \max_{i=1,\ldots,N_j} \reg\big(x,\xi^{j,i}\big) \\
		& \text{s.t.}\ \xinX.
	\end{align*}
	\item If additionally $f^*>0$, the worst-case relative regret is attained at one of the generators of $\UU_1,\ldots,\UU_m$:
	\[
		\sup_{\xiinU} \reg_{\operatorname{rel}}(x,\xi) = \max_{j=1,\ldots,m}\ \max_{i=1,\ldots,N_j} \reg_{\operatorname{rel}}\big(x,\xi^{j,i}\big).
	\]
	And, $\scriptRRrel$ is equivalent to
	\begin{align*}
		& \inf\ \max_{j=1,\ldots,m}\ \max_{i=1,\ldots,N_j} \reg_{\operatorname{rel}}\big(x,\xi^{j,i}\big) \\
		& \text{s.t.}\ \xinX.
	\end{align*}
\end{enumerate}
\end{corollary}
\needspace{3\baselineskip}%
\begin{proof}
	Fix $\xinX$, and let $\UU=\bigcup_{j=1}^m \UU_j$.
	We only show the first statement, as the second follows analogously using Theorem~\ref{th:polytopes-ii}.
	It holds:
	\begin{align*}
		\sup_{\xiinU} \reg(x,\xi)
		&= \sup_{j=1,\ldots,m}\ \sup_{\xi\in\UU_j} \reg(x,\xi) \\
		&= \max_{j=1,\ldots,m}\ \max_{i=1,\ldots,N_j} \reg\big(x,\xi^{j,i}\big),
	\end{align*}
	where we applied Theorem~\ref{th:polytopes-i} to each $\UU_j$ individually, which is possible, since Assumption~\ref{ass:intro} carries over from $\UU$ to each $\UU_j\subseteq\UU$.
\end{proof}

\subsection{Box uncertainty}
\label{subsec:polytopes-interval}

Boxes $\UU = \prod_{i=1}^M [a_i,b_i] \subseteq \RR^M$ with $a_i<b_i$ are a widely used class of polytopal uncertainty sets.
As a Cartesian product of the polytopes $[a_i,b_i] = \conv\{a_i,b_i\}$, $\UU$ is a polytope generated by the $2^M$ points $\xi^\epsilon$ with $\xi^\epsilon_i \coloneq a_i+\epsilon_i(b_i-a_i)$ for $\epsilon\in\{0,1\}^M$ \parencite[cf.][]{Schrijver1994}, so Theorem~\ref{th:polytopes} applies.
For $M=1$, for instance, $\max_{\xi \in [a, b]} \reg(x, \xi) = \max\{\reg(x, a), \reg(x, b)\}$.
This extends \textcite[Proposition~7]{Aissi2009} from linear objective functions to arbitrary $f$ with affine uncertainty.
For $f$ from Example~\ref{ex:cartesian-product} and the full rectangle $\UU = [0,1]\times[a,b]$, the four generators coincide with those of Example~\ref{ex:cartesian-product}.
Hence, enlarging $\UU$ from two line segments to the full rectangle changes neither the worst-case regret nor the regret robust solution, which is again $(\sqrt{3}-1)/2$ for $a=0$ and $b=1$.
\section{Extension result for arbitrary uncertainty}\label{sec:polyhedrons}
In this section, we drop the assumption that $\UU$ is a polytope and analyze how the (relative) regret robust counterpart over $\UU$ relates to the one over its convex hull $\conv(\UU)$.
An arbitrary set $\UU$ might lack any geometric structure. %
However, it can be expanded to $\conv(\UU)$, which allows us to apply convexity arguments. 
This process is referred to as \textit{convexification} in the following.
We show below that convexification does not change the (relative) regret robust counterpart, see Proposition~\ref{prop:polyhedrons-rr}.

Let $\UU\subseteq\RR^M$.
Recall that the proof of Theorem~\ref{th:polytopes} relies, via Proposition~\ref{prop:quasiconv-polytope}, on expressing any $\xiinU$ as a convex combination of the generators $\xi^1,\ldots,\xi^N$ of a polytopal $\UU$.
This convex-combination argument extends to arbitrary uncertainty sets as well.
By the Representation Theorem \cite{Caratheodory1911}, any $\xi'\in\conv(\UU)$ can be written as a convex combination of finitely many scenarios $\xi^1,\ldots,\xi^k \in \UU$ for some $k \in \NN$:
\begin{align*}
	\xi' = \sum_{i=1}^k \lambda_i \xi^i, \quad \text{where } \lambda_i \ge 0 \text{ and } \sum_{i=1}^k \lambda_i = 1.
\end{align*}
If $f$ has affine uncertainty, then $\fstarxi=\inf_{x\in\XX} f_x(\xi)$ is real-valued and concave not only on $\UU$ but on all of $\conv(\UU)$ by Proposition~\ref{prop:fstar-konkav}.
In particular, Assumption~\ref{ass:intro} also holds for $\conv(\UU)$ in place of $\UU$.
Similarly, $f^*>0$ on $\UU$ implies $f^*>0$ on $\conv(\UU)$, since $f^*(\xi')\geq\sum_{i=1}^k\lambda_i f^*(\xi^i)>0$ for every $\xi'=\sum_{i=1}^k\lambda_i\xi^i\in\conv(\UU)$.
Hence, the relative regret remains well-defined on $\conv(\UU)$.
The findings from Section~\ref{sec:polytopes} can also be extended to arbitrary uncertainty sets $\UU$:

\begin{corollary}
\normalfont
	\label{cor:polyhedrons}
	If $f\colon\XX\times\conv(\UU)\rightarrow\RR$ has affine uncertainty, the following hold for any $\xinX$:
	\begin{enumerate}
		\item
		\begin{align*}
			\sup_{\xi'\in \conv(\UU)} \reg(x,\xi') = \sup_{\xiinU} \regxxi.
		\end{align*}
		\item If additionally $f^*>0$, then
		\begin{align*}
			\sup_{\xi'\in \conv(\UU)} \reg_{\operatorname{rel}}(x,\xi') = \sup_{\xiinU} \reg_{\operatorname{rel}}(x,\xi).
		\end{align*}
	\end{enumerate}
\end{corollary}
\begin{proof}
	Fix $\xinX$.
	By affine uncertainty, $f_x$ is affine on $\conv(\UU)$, and by Proposition~\ref{prop:fstar-konkav}, $f^*$ is real-valued and concave on $\conv(\UU)$.

	\begin{enumerate}
		\item As the difference of a real-valued affine and a real-valued concave function, $\reg(x,\cdot) = f_x - f^*$ is real-valued and convex, and in particular quasiconvex, on $\conv(\UU)$.
		Proposition~\ref{prop:quasiconv-polytope} yields
		\begin{align*}
			\sup_{\xi'\in\conv(\UU)}\reg(x,\xi') = \sup_{\xiinU}\reg(x,\xi).
		\end{align*}
		
		\item Let $f^*>0$ on $\UU$.
		As noted above, then also $f^*>0$ on $\conv(\UU)$.
		By the same arguments as in the proof of Theorem~\ref{th:polytopes-ii}, now with $\conv(\UU)$ in place of $\UU$, all sublevel sets of $\reg_{\operatorname{rel}}(x,\cdot)$ are convex, \ie $\reg_{\operatorname{rel}}(x,\cdot)$ is quasiconvex on $\conv(\UU)$.
		Proposition~\ref{prop:quasiconv-polytope} yields
	\begin{equation*}
		\sup_{\xi'\in\conv(\UU)}\reg_{\operatorname{rel}}(x,\xi') = \sup_{\xiinU}\reg_{\operatorname{rel}}(x,\xi). \qedhere
	\end{equation*}
	\end{enumerate}
\end{proof}

In contrast to the case of polytopal uncertainty sets, Corollary~\ref{cor:polyhedrons} only asserts equality of the two suprema without ensuring their attainment.
Neither need be attained, since an arbitrary $\UU$ may fail to be compact, and so may $\conv(\UU)$.
Nevertheless, since the worst-case (relative) regrets over $\UU$ and $\conv(\UU)$ coincide for every $\xinX$, so do the (relative) regret robust counterparts:

\begin{proposition}
\normalfont
	\label{prop:polyhedrons-rr}
	If $f\colon\XX\times\conv(\UU)\rightarrow\RR$ has affine uncertainty, then:
	\begin{enumerate}
		\item $\scriptRRU{\UU}$ and $\scriptRRU{\conv(\UU)}$ are identical.
		\item If additionally $f^*>0$, $\scriptRRrelU{\UU}$ and $\scriptRRrelU{\conv(\UU)}$ are identical as well.
	\end{enumerate}
\end{proposition}

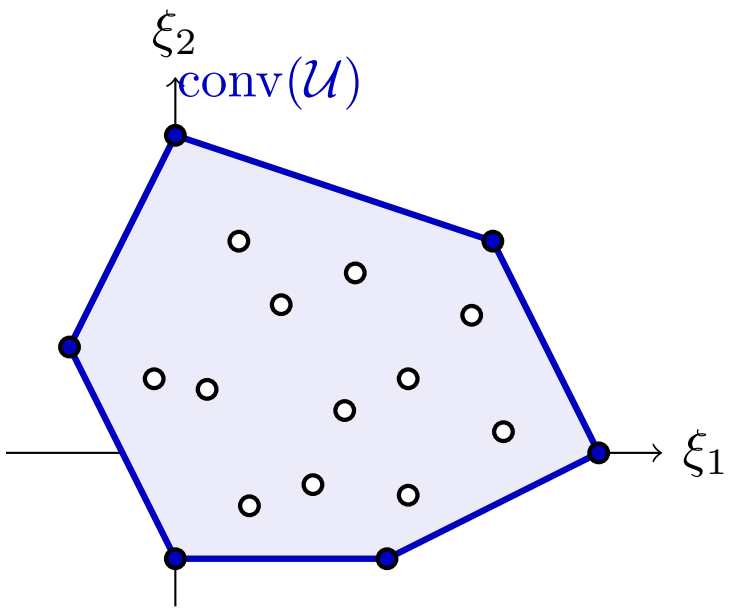
\begin{figure}[ht]
	\centering
	\begin{tikzpicture}[scale=0.7, every node/.style={font=\small}]
		\coordinate (p1) at (-1,1);
		\coordinate (p2) at (0,3);
		\coordinate (p3) at (3,2);
		\coordinate (p4) at (4,0);
		\coordinate (p5) at (2,-1);
		\coordinate (p6) at (0,-1);
		\coordinate (q1) at (0.3,0.6);
		\coordinate (q2) at (1.0,1.4);
		\coordinate (q3) at (2.2,0.7);
		\coordinate (q4) at (1.3,-0.3);
		\coordinate (q5) at (0.6,2.0);
		\coordinate (q6) at (1.7,1.7);
		\coordinate (q7) at (2.8,1.3);
		\coordinate (q8) at (3.1,0.2);
		\coordinate (q9) at (2.2,-0.4);
		\coordinate (q10) at (0.7,-0.5);
		\coordinate (q11) at (-0.2,0.7);
		\coordinate (q12) at (1.6,0.4);

		\draw[->] (-1.6,0) -- (4.6,0) node[right] {$\xi_1$};
		\draw[->] (0,-1.45) -- (0,3.55) node[above] {$\xi_2$};

		\fill[darkblue!8] (p1) -- (p2) -- (p3) -- (p4) -- (p5) -- (p6) -- cycle;
		\draw[very thick, darkblue] (p1) -- (p2) -- (p3) -- (p4) -- (p5) -- (p6) -- cycle;

		\foreach \p in {p1,p2,p3,p4,p5,p6} {
			\filldraw[fill=darkblue, draw=black, thick] (\p) circle (2.5pt);
		}
		\foreach \q in {q1,q2,q3,q4,q5,q6,q7,q8,q9,q10,q11,q12} {
			\filldraw[fill=white, draw=black, thick] (\q) circle (2.5pt);
		}

		\node[darkblue, above] at (0.9,3.05) {$\conv(\UU)$};
	\end{tikzpicture}
	\caption{Convexification of an unstructured finite uncertainty set. The unfilled points represent the original scenarios in $\UU$, while the filled points are the extreme points of $\conv(\UU)$ that remain after the reduction.}
	\label{fig:example-convexification}
\end{figure}

\subsection{Application to arbitrary uncertainty sets}
\label{sec:application-arbitrary-uncertainty}
If $\conv(\UU)$ is generated by a finite subset of $\UU$, \ie if there exists a finite $\mathcal{F}\subseteq\UU$ with $\conv(\mathcal{F}) = \conv(\UU)$, or equivalently $\UU \subseteq \conv(\mathcal{F})$, Proposition~\ref{prop:polyhedrons-rr} and Corollary~\ref{cor:polytopes-rr} yield a two-step reduction: first, we replace $\UU$ by $\conv(\UU)$, second, we reduce $\conv(\UU)$ to its extreme points.
Hence, $\scriptRRU{\UU}$ and $\scriptRRU{\ext(\conv(\UU))}$ are identical, and the same holds for $\scriptRRrelU{\UU}$ and $\scriptRRrelU{\ext(\conv(\UU))}$ if $f^*>0$.
We illustrate the uncertainty reduction with an example:
\begin{example}
	\label{ex:convexification}
	Consider a two-dimensional, discrete uncertainty set $\UU \subseteq \RR^2$ consisting of finitely many scenarios $\xi = (\xi_1, \xi_2)^T$ without any convex structure, \cf the white and blue points in Fig.~\ref{fig:example-convexification}. 
	By Proposition~\ref{prop:polyhedrons-rr}, we can replace $\UU$ by its convex hull $\conv(\UU)$, which is a polytope, without changing $\scriptRR$ (or $\scriptRRrel$). 
	By Corollary~\ref{cor:polytopes-rr}, $\conv(\UU)$ can then be reduced to its extreme scenarios $\ext(\conv(\UU))$.
	In Fig.~\ref{fig:example-convexification}, these extreme scenarios are given as filled, blue points, while the unfilled points are non-extreme scenarios contained in the interior of $\conv(\UU)$ and hence irrelevant for the worst-case regret.
\end{example}

\section{Computational experiment}
\label{sec:computational-study}
In this section, we investigate computational advantages of uncertainty reduction in minmax regret problems, \cf Proposition~\ref{prop:polyhedrons-rr}. We compare runtimes for multiple $\scriptRR$ instances with the original uncertainty set $\UU$ against a reduced set $\VV \subseteq \UU$, which satisfies $\conv(\VV) = \conv(\UU)$ for the exact methods, \eg $\VV = \ext(\conv(\UU))$, the smallest such set, as every such $\VV$ contains $\ext(\conv(\VV)) = \ext(\conv(\UU))$, \cf Example~\ref{ex:convexification}.

We consider the $0$-$1$ knapsack problem, a classical combinatorial optimization problem with many applications, \eg in finance, logistics, or engineering.
A common situation in practice is that the profits of the items are uncertain.
For $n$ items, let $w=(w_1, \ldots, w_n)^T\in \mathbb{Z}^n_{>0}$ denote the weights and $b\in\mathbb{Z}_{>0}$ the knapsack capacity.
Let $p(\xi) = (p_1(\xi), \ldots, p_n(\xi))^T \in \RR_{>0}^n$ contain the profit values for all items under scenario $\xi \in \UU \subseteq \RR^M$, where $\xi$ collects $M$ factors that drive the profits, \cf the uncertainty set paragraph below.

The $0$-$1$ knapsack problem is traditionally formulated as a maximization problem.
Considering uncertain profits, we face the family $(\PP(\xi), \xi\in \UU)$ of optimization problems
\begin{align*}
	\PP(\xi) \colon \quad \max_{x \in \XX}\ p(\xi)^T x
\end{align*}
where $\XX = \{x \in \{0,1\}^n : w^T x \leq b\}$ is the feasible set.
Applying the minmax regret robust approach yields the \textit{minmax regret robust knapsack problem with discrete uncertainty} \parencite[cf.][]{Furini2015}:
\begin{align*}
	\min_{x \in \XX}\ \max_{\xi \in \UU} \left(\max_{x' \in \XX} p(\xi)^T x' - p(\xi)^T x \right).
\end{align*}
\needspace{2\baselineskip}%
The minmax robust knapsack problem is strongly NP-hard for unbounded $\UU$, and weakly NP-hard for fixed $|\UU|<\infty$ \cite{Kouvelis1997}. %
The regret version of it with interval uncertainty is $\Sigma^p_2$-complete \cite{Deineko2010}, yet we could not find any reference for the regret version with discrete uncertainty\footnote{\textcite{Aissi2009} attribute pseudo-polynomial time algorithms for this problem to \textcite{Kouvelis1997}, who, however, show this only for the minmax knapsack.}. %
For each scenario $\xi\in\UU$, evaluating $f^*(\xi)$ is itself a $0$-$1$ knapsack problem, which is weakly NP-hard \cite{Pisinger2005}. %
Solving $\scriptRRU{\UU}$ over $x\in\XX$ with $N=|\UU|$ regrets therefore requires $N$ such subproblems, one per scenario. 
Both the number of subproblems and the number of regrets scale with $N$, so replacing $\UU$ by $\VV$ with $|\VV|\ll|\UU|$ reduces both accordingly, without changing the minimizers or the optimal value, \cf Proposition~\ref{prop:polyhedrons-rr} and Corollary~\ref{cor:polytopes-rr}.
Since all profits are positive, we have $f^* > 0$, and hence the reduction applies to the relative regret as well, \cf Proposition~\ref{prop:polyhedrons-rr}.
As the constraints of $\scriptRRrelU{\cdot}$ only differ by the constant factors $1/\fstarxi$, its size and the effect of the reduction are the same, and we restrict the experiment to the regret.

\subsection{Experimental setup}

\paragraph{Uncertainty set}
\label{par:uncertainty-set} 
Unlike \textcite{Furini2015}, who considered box uncertainty which directly yields its extreme scenarios based on the interval bounds, we assume finite, discrete uncertainty generated by a linear factor model, which is standard in applications such as finance \parencites[p.~201]{Fabozzi2009}[p.~281]{Sharpe1963} or engineering \cite[p.~22]{Ghanem1991} and a special case of the affine parametrization of uncertain data that robust linear optimization assumes in general \cite[p.~7]{BenTal2009}.
In such a model, the profits $p = B\xi + \varepsilon$ of all $n$ items are driven by a few common factors $\xi = (\xi_1, \ldots, \xi_M)^T$, \eg the level of the stock market or a price index, with factor loadings $B \in \RR_{\geq 0}^{n \times M}$, \ie the sensitivities of the profits to the factors, and item-specific residuals $\varepsilon$ with expected value zero \cite[p.~281]{Sharpe1963}.
We omit $\varepsilon$ and consider the expected profits given $\xi$:
\begin{align*}
	p(\xi) \coloneq B \xi.
\end{align*}
The scenarios thus describe the factor levels: the model is robust against unfavorable factor levels, while the item-specific residuals enter with their expected value.
Since $p(\xi)^T x = \xi^T B^T x$ is affine in $\xi$ for every $x \in \XX$, the knapsack problem has affine uncertainty, and the results of Sections~\ref{sec:polytopes} and \ref{sec:polyhedrons} apply to $\UU \subseteq \RR^M$, whose dimension is the number of factors $M$, not the number of items $n$.
The factor levels are positive and follow a log-normal distribution \parencite[cf.][p.~71]{Korn2014}.
Specifically, for factor $j$ in scenario $i$,
\begin{align*}
	\ln(\xi_j^i) \coloneq \mu + \Phi_i + \Psi_{ji} \quad \sim \quad \mathcal{N}(\mu, \sigma_{\mathrm{com}}^2 + \sigma_{\mathrm{ind}}^2),
\end{align*}
where $\mu$ is a constant base level, $\Phi_i\sim \mathcal{N}(0, \sigma_{\mathrm{com}}^2)$ is a common random component shared by all factors $1,\ldots,M$, causing correlation between the factors within the same scenario $i$, while $\Psi_{ji}\sim \mathcal{N}(0, \sigma_{\mathrm{ind}}^2)$ is specific to factor $j$.
Unlike $\varepsilon$, $\Psi_{ji}$ is part of the scenario, and without it, all factors would coincide.
The resulting uncertainty set is $\UU = \{\xi^1, \ldots, \xi^N\} \subset \RR_{>0}^M$.
For our experiment, we set $\mu = 3.5$, $\sigma_{\mathrm{com}} = 0.3$, and $\sigma_{\mathrm{ind}} = 0.2$.
The entries of $B$ are sampled uniformly from $[0,1]$, so all profits are positive.

We solve every instance for two knapsack problems that share the same uncertainty set $\UU$, but have different profits $p(\xi)$.
The first has $n = 100$ items with $B$ as above.
The second has $n = M$ items with $B = I_M$, \ie $p(\xi) = \xi$, a reference case without common factors, in which every item is driven by its own factor and the dimension of $\UU$ equals the number of items.
Since the reduced set $\VV$ depends only on $\UU$, the preprocessing is the same for both problems, and their runtimes differ only in solving $\scriptRRU{\UU}$ and $\scriptRRU{\VV}$.

\paragraph{Computational setup} All experiments were run on a single compute node of a cluster equipped with two AMD EPYC 7742 processors (64 cores each, base clock 2.25\,GHz), using Python~3.9 and Gurobi~12 \cite{Gurobi2023} as the LP/MIP solver.
Each reduction method, followed by $\scriptRRU{\VV}$ for both knapsack problems, and the baseline $\scriptRRU{\UU}$ ran for each $M$ as an independent single-threaded process with a memory limit of $60$\,GB, and with a time limit of $35$\,h for QuickHull.
In Step~\ref{step:membership-test}, we keep a single Gurobi model, update only its right-hand side for each tested point, and append a column for each new extreme point.
Thus, the dual simplex method (\texttt{Method=1}) is warm-started from the previous basis, similar to the reoptimization in \textcite[Section~5]{Dula1996}.

\paragraph{Experiment specification}
In the experiment, we consider different problem sizes by $M\in\{2,\ldots,10\}$, $N=|\UU|\in\{10^4,10^5,10^6\}$ and $n \in \{M, 100\}$. For each combination of $M$ and $N$, we generate 5 random instances and compute the average $|\VV|$ and average runtimes, see Section~\ref{S-app:results-knapsack}.
We exclude $M=1$, where $\ext(\conv(\UU))$ is trivially the two scenarios with the smallest and largest factor level.
For $N<10^4$, many scenarios lie on the boundary of $\conv(\UU)$ in higher dimensions, leaving little room for reduction, while $M>10$ or $N>10^6$ would only increase the runtime of the experiment without further insight.
For both knapsack problems, we follow \textcite{Furini2015}: the weights $w_k$ are sampled uniformly from $\{1,\ldots, 100\}$, and the capacity is $b = \lfloor\sum_{k=1}^n w_k / 2\rfloor$. %

\subsection{Uncertainty reduction}
\label{sec:lp-filtering}
A naive approach to obtain $\ext(\conv(\UU))$ computes the convex hull $\conv(\UU)$ and extracts its extreme points.
A common choice is QuickHull \cite{Barber1996}, which determines $\conv(\UU)$ by its facets, but is expensive in higher dimensions, as the worst-case number of facets of a polytope with at most $N \coloneq |\UU|$ vertices is $\mathcal{O}(N^{\lfloor M/2 \rfloor})$ \parencite[cf.][]{Klee1966}.
Yet, our goal is to find only the extreme points $\ext(\conv(\UU))$, without the facet description of the convex hull.
Following \textcite{Dula1996}, we refer to $\ext(\conv(\UU))$ as the \emph{frame} of $\UU$ and to the problem of finding it as the \emph{frame problem}.
Here, $\UU \subseteq \RR^M$ is any finite set of scenarios $\xi$.
We propose three approaches, an \emph{approximate frame identification} by random sampling in Step~\ref{step:random-direction-sampling} \parencite[cf.][]{Damle2017}, an \emph{exact frame identification} that additionally applies Step~\ref{step:membership-test}, an adaptation of BUILD \parencite{Dula1996}, and returns precisely $\ext(\conv(\UU))$, and a \emph{superset frame identification} that replaces Step~\ref{step:membership-test} by a cheaper membership test and returns a superset of $\ext(\conv(\UU))$ with the same convex hull.
Step~\ref{step:random-direction-sampling} cheaply initializes BUILD with extreme points, and our membership test makes its LP-based initialization unnecessary, \cf \textit{Correctness} below.
Algorithm~\ref{alg:frame} summarizes all variants.
\begin{enumerate}[label=\arabic*., ref=\arabic*]
	\item \textit{Random direction sampling.}
	\label{step:random-direction-sampling}
	Starting from $\VV_0 \coloneq \emptyset$, we repeatedly draw a batch $\mathcal{D} \subseteq \RR^M$ of $s$ independent random directions $d \sim \mathcal{N}(0, I_M)$ and add $\arg\max_{\xi \in \UU} \xi^T d$ to $\VV_0$ for every $d \in \mathcal{D}$ and for its negative $-d$.
	If the maximizer is not unique,\footnote{This has probability zero \parencite[proof of Theorem~2.3]{Damle2017}.} $\arg\max$ denotes the lexicographically largest maximizer. %
	After each batch, we stop as soon as
	\begin{align}
		m \geq \frac{1}{2} |\VV_0| \log\bigl(|\VV_0| / \delta\bigr), \label{eq:coupon-collector}
	\end{align}
	where $\delta \in (0,1)$ is a prescribed parameter and $m$ denotes the total number of directions drawn so far, counting $d$ and $-d$ as one.
	In our experiment, we set $\delta = 0.01$, since the number of draws grows only logarithmically in $1/\delta$, \cf \textit{Stopping criterion} below, and $s=10$, which only determines how often criterion~\eqref{eq:coupon-collector} is checked.

	\item \textit{Membership test.}
	\label{step:membership-test}
	Starting from $\VV \coloneq \VV_0$ and ${\mathcal{T} \coloneq \UU \setminus \VV}$, we test every $\xi \in \mathcal{T}$ for membership in $\conv(\VV)$:
	\begin{align*}
		LP(\xi)\colon \quad & \text{find}\ (\lambda_1,\ldots,\lambda_{|\VV|})^T \\
		& \text{s.t.}\ \sum_{l=1}^{|\VV|} \lambda_l v^l = \xi, \\
		& \phantom{\text{s.t.}}\ \sum_{l=1}^{|\VV|} \lambda_l = 1, \\
		& \phantom{\text{s.t.}}\ \lambda_l \geq 0 \quad \text{for all } l = 1,\ldots,|\VV|,
	\end{align*}
	where $v^1,\ldots,v^{|\VV|}$ denote the elements of the current $\VV$.
	If $LP(\xi)$ is feasible, then $\xi \in \conv(\VV) \subseteq \conv(\UU \setminus \{\xi\})$, thus $\xi$ is no extreme point of $\conv(\UU)$ and is removed from $\mathcal{T}$.
	Otherwise, Gurobi \cite{Gurobi2023} returns a vector $(y, y_0)$ as the attribute \texttt{FarkasDual},\footnote{This attribute is available after \texttt{optimize()} if the parameter \texttt{InfUnbdInfo} is set to~1. Farkas' lemma \cite[Corollary~7.1d]{Schrijver1994}, applied to the constraint matrix with columns $(v^l, 1)$ and the right-hand side $(\xi, 1)$, yields $(y, y_0) \in \RR^M \times \RR$ with $y^T v^l + y_0 \geq 0$ for all $l = 1,\ldots,|\VV|$ and $y^T \xi + y_0 < 0$. Hence $(-y)^T \xi > -y_0 \geq (-y)^T v^l$ for all $l$.} such that $d \coloneq -y$ is the normal vector of a hyperplane separating $\xi$ from $\conv(\VV)$, \cf Step~2 of BUILD.
	Then ${\xi^* \coloneq \arg\max_{\xi' \in \mathcal{T}} \xi'^T d}$ is a new extreme point of $\conv(\UU)$, \cf Step~3a of BUILD, which is added to $\VV$ and removed from $\mathcal{T}$, and $\xi$ is tested again against the enlarged $\VV$.
	If the maximizer is not unique, we take the lexicographically largest one as in Step~\ref{step:random-direction-sampling}, which is a simple sorting as suggested by \textcite[p.~362]{Dula1996}.
	Following the implementation NEW \cite[Section~5]{Dula1996}, we omit the corresponding minimization in Step~3b of BUILD.
	The superset frame identification omits the enlargement of $\VV$ and keeps $\xi$ instead, \cf Section~\ref{sec:superset-frame}.
\end{enumerate}

\begin{algorithm}[t]
\caption{Frame identification. All variants apply Step~\ref{step:random-direction-sampling}. The approximate variant returns $\VV_0$, the superset variant tests every $\xi \in \UU \setminus \VV_0$ once against $\VV_0$, \cf Section~\ref{sec:superset-frame}, and the exact variant applies Step~\ref{step:membership-test}.}
\label{alg:frame}
\begin{algorithmic}[1]
\Require finite, nonempty $\UU \subseteq \RR^M$, $\delta \in (0,1)$, batch size $s \in \NN$, variant $\in \{\text{approximate}, \text{superset}, \text{exact}\}$
\Ensure $\VV_0 \subseteq \ext(\conv(\UU))$, $\VV_1 \supseteq \ext(\conv(\UU))$ with $\conv(\VV_1) = \conv(\UU)$, or $\VV = \ext(\conv(\UU))$, \cf Propositions~\ref{prop:frame-exact} and \ref{prop:frame-superset}
\State $\VV_0 \gets \emptyset$, $m \gets 0$ \Comment{Step~\ref{step:random-direction-sampling}}
\Repeat
	\State draw $s$ independent directions $d \sim \mathcal{N}(0, I_M)$ and collect them in $\mathcal{D}$
	\State $\VV_0 \gets \VV_0 \cup \bigl\{\arg\max_{\xi \in \UU} \xi^T d,\ \arg\max_{\xi \in \UU} \xi^T (-d) \bigm| d \in \mathcal{D}\bigr\}$
	\State $m \gets m + s$
\Until{$m \geq \frac{1}{2} |\VV_0| \log\bigl(|\VV_0| / \delta\bigr)$}
\If{variant $=$ approximate}
	\State \Return $\VV_0$
\ElsIf{variant $=$ superset} \Comment{Section~\ref{sec:superset-frame}}
	\State \Return $\VV_1 \gets \VV_0 \cup \bigl\{\xi \in \UU \setminus \VV_0 \bigm| LP(\xi) \text{ with } \VV = \VV_0 \text{ is infeasible}\bigr\}$
\EndIf
\State $\VV \gets \VV_0$, $\mathcal{T} \gets \UU \setminus \VV_0$ \Comment{Step~\ref{step:membership-test}}
\While{$\mathcal{T} \neq \emptyset$}
	\State choose $\xi \in \mathcal{T}$
	\While{$\xi \in \mathcal{T}$}
		\If{$LP(\xi)$ is feasible} \Comment{$\xi \in \conv(\VV)$}
			\State $\mathcal{T} \gets \mathcal{T} \setminus \{\xi\}$
		\Else \Comment{$\xi \notin \conv(\VV)$}
			\State $d \gets -y$ for the separating vector $(y, y_0)$ of $LP(\xi)$
			\State $\xi^* \gets \arg\max_{\xi' \in \mathcal{T}} \xi'^T d$
			\State $\VV \gets \VV \cup \{\xi^*\}$, $\mathcal{T} \gets \mathcal{T} \setminus \{\xi^*\}$
		\EndIf
	\EndWhile
\EndWhile
\State \Return $\VV$
\end{algorithmic}
\end{algorithm}

\begin{figure}[t]
\centering
\tikzset{
  cloud/.style={circle,fill=gray!45,inner sep=1.1pt},
  found/.style={circle,fill=black,inner sep=1.6pt},
  missed/.style={circle,draw=red!80!black,thick,fill=white,inner sep=1.6pt}
}
\begin{subfigure}[t]{0.48\textwidth}
\centering
\begin{tikzpicture}[scale=0.75,>=stealth,font=\small]
  \draw[->,gray!70] (0,0) -- (6.6,0) node[black,right] {$\xi_1$};
  \draw[->,gray!70] (0,0) -- (0,6.6) node[black,above] {$\xi_2$};
  \draw[dashed,gray!70]
    (0.8,1.2) -- (1.6,0.7) -- (3.2,1.1) -- (5.2,2.6) -- (5.5,3.6)
    -- (5.6,4.6) -- (4.3,5.6) -- (2.1,4.4) -- (1.0,2.8) -- cycle;
  \foreach \p in {(2.0,2.0),(2.6,2.4),(3.0,3.2),(3.6,2.8),(2.4,3.4),(3.4,4.0),
                  (4.2,3.4),(4.6,4.2),(1.8,2.6),(2.8,1.8),(3.8,4.6),(2.2,3.0),
                  (4.0,2.2),(1.4,1.8),(3.0,2.6),(4.4,2.9),(5.15,4.0)}
    \node[cloud] at \p {};
  \draw[gray!60] (3.1,5.96) -- (5.5,5.24);
  \draw[gray!60] (0.4,1.06) -- (2.8,0.34);
  \coordinate (c) at (1.0,5.3);
  \fill[black!60] (c) circle (1pt);
  \draw[->,thick] (c) -- ++(0.22,0.75) node[above right=-2pt] {$d_1$};
  \draw[->,thick] (c) -- ++(0.6,-0.36) node[right=-1pt] {$d_2$};
  \draw[->,thick] (c) -- ++(-0.29,0.73) node[left=-1pt] {$d_3$};
  \node[found,label={[font=\footnotesize]above right:$d_1^{+}\!,d_3^{+}$}] at (4.3,5.6) {};
  \node[found,label={[font=\footnotesize]below:$d_1^{-}$}] at (1.6,0.7) {};
  \node[found,label={[font=\footnotesize]right:$d_2^{+}$}] at (5.2,2.6) {};
  \node[found,label={[font=\footnotesize]left:$d_2^{-}$}] at (1.0,2.8) {};
  \node[found,label={[font=\footnotesize]below right:$d_3^{-}$}] at (3.2,1.1) {};
  \node[missed] at (0.8,1.2) {};
  \node[missed] at (5.5,3.6) {};
  \node[missed] at (5.6,4.6) {};
  \node[missed] at (2.1,4.4) {};
\end{tikzpicture}
\caption{Step~\ref{step:random-direction-sampling}: directions $d_1, d_2, d_3$ (top left), supporting lines orthogonal to $d_1$ (gray), detected support points (black) and missed extreme points (red).}
\label{fig:lp-filtering-step1}
\end{subfigure}
\hfill
\begin{subfigure}[t]{0.48\textwidth}
\centering
\begin{tikzpicture}[scale=0.75,>=stealth,font=\small]
  \draw[->,gray!70] (0,0) -- (6.6,0) node[black,right] {$\xi_1$};
  \draw[->,gray!70] (0,0) -- (0,6.6) node[black,above] {$\xi_2$};
  \fill[blue!10]
    (1.6,0.7) -- (3.2,1.1) -- (5.2,2.6) -- (4.3,5.6) -- (1.0,2.8) -- cycle;
  \draw[blue!60!black,thick]
    (1.6,0.7) -- (3.2,1.1) -- (5.2,2.6) -- (4.3,5.6) -- (1.0,2.8) -- cycle;
  \draw[dashed,gray!70]
    (0.8,1.2) -- (1.6,0.7) -- (3.2,1.1) -- (5.2,2.6) -- (5.5,3.6)
    -- (5.6,4.6) -- (4.3,5.6) -- (2.1,4.4) -- (1.0,2.8) -- cycle;
  \foreach \p in {(2.0,2.0),(2.6,2.4),(3.0,3.2),(3.6,2.8),(2.4,3.4),(3.4,4.0),
                  (4.2,3.4),(4.6,4.2),(1.8,2.6),(2.8,1.8),(3.8,4.6),(2.2,3.0),
                  (4.0,2.2),(1.4,1.8),(3.0,2.6),(4.4,2.9)}
    \node[cloud] at \p {};
  \draw[blue!60!black,densely dotted,thick] (5.2,2.6) -- (5.6,4.6) -- (4.3,5.6);
  \node[cloud,label={[font=\footnotesize,inner sep=1pt]below:$\xi$}] (p) at (5.15,4.0) {};
  \draw[->,thick] (p) -- ++(0.67,0.2) node[below right=-2pt] {$d$};
  \foreach \p in {(1.6,0.7),(3.2,1.1),(5.2,2.6),(4.3,5.6),(1.0,2.8)}
    \node[found] at \p {};
  \foreach \p in {(0.8,1.2),(5.5,3.6),(2.1,4.4)}
    \node[missed] at \p {};
  \node[missed,label={[font=\footnotesize]above right:$\xi^*$}] at (5.6,4.6) {};
  \node[align=left,font=\footnotesize,anchor=west] at (0.1,6.2)
    {$\conv(\VV_0)$ after Step~\ref{step:random-direction-sampling}};
\end{tikzpicture}
\caption{Step~\ref{step:membership-test}: points in $\conv(\VV_0)$ (shaded) are discarded. For $\xi$, the maximizer $\xi^*$ in direction $d$ is added, enlarging the hull (dotted).}
\label{fig:lp-filtering-step2}
\end{subfigure}
\caption{Frame identification by Algorithm~\ref{alg:frame} for $M=2$, dashed: $\conv(\UU)$.}
\label{fig:lp-filtering}
\end{figure}

\paragraph{Correctness}
\label{sec:correctness}
Step~\ref{step:membership-test} differs from BUILD in two ways.
First, BUILD tests membership by LP2, a conic formulation without the constraint $\sum_l \lambda_l = 1$, and uses its optimal dual solution as normal vector of the separating hyperplane \cite[Proposition~5]{Dula1996}.
LP2 therefore requires an initialization with $M+1$ affinely independent elements of the frame whose convex hull contains the origin in its interior \cite[Section~4]{Dula1996}.
$LP(\xi)$ needs no such initialization, so we start from $\VV_0$ of Step~\ref{step:random-direction-sampling}.
Second, $LP(\xi)$ is a feasibility problem, and the vector $(y, y_0)$ of Farkas' lemma replaces the optimal dual solution of LP2, which suffices, since the proof of Proposition~4 in \textcite{Dula1996} only requires a hyperplane separating $\xi$ from $\conv(\VV)$.

For exactness, it is essential that $\xi^*$ and not $\xi$ itself is added if $LP(\xi)$ is infeasible, since a point outside $\conv(\VV)$ need not be an extreme point of $\conv(\UU)$, \cf the point $\xi$ in Fig.~\ref{fig:lp-filtering-step2}.
Adding $\xi$ instead would only yield a superset of $\ext(\conv(\UU))$, \cf Section~\ref{sec:superset-frame}.

\begin{proposition}
\normalfont
	\label{prop:frame-exact}
	Let $\UU \subseteq \RR^M$ be finite and nonempty.
	The following hold for Algorithm~\ref{alg:frame}:
	\begin{enumerate}
		\item $\VV_0 \subseteq \ext(\conv(\UU))$.
		\item Step~\ref{step:membership-test} terminates after exactly $|\UU| - |\VV_0|$ linear programs, each with at most $|\ext(\conv(\UU))|$ variables, and returns $\VV = \ext(\conv(\UU))$.
	\end{enumerate}
\end{proposition}
\begin{proof}
	\begin{enumerate}
		\item Let $v \in \VV_0\subseteq \RR^M$ from Step~\ref{step:random-direction-sampling}, \ie $v$ is the lexicographically largest element of $F_d \coloneq \arg\max_{\xi \in \UU} \xi^T d$ for some direction $d$.
		Hence, for all $v' \in F_d$ and $j \in \{1,\ldots,M\}$,
		\begin{align}
			v'_h = v_h \ \text{for all } h < j \implies v_j \ge v'_j. \label{eq:lex-largest}
		\end{align}

		Assume $v \in \conv(\UU \setminus \{v\})$.
		Then there exist $\xi^1,\ldots,\xi^k \in \UU \setminus \{v\}$ and $\lambda_1,\ldots,\lambda_k > 0$ with $\sum_{i=1}^{k} \lambda_i = 1$ such that $v = \sum_{i=1}^{k} \lambda_i \xi^i$.
		By definition of $F_d$, we have $d^T \xi^i \le d^T v$ for all $i$, thus
		\begin{align*}
			d^T v = \sum_{i=1}^{k} \lambda_i d^T \xi^i \leq \sum_{i=1}^{k} \lambda_i d^T v = d^T v.
		\end{align*}
		Hence equality holds throughout, and since $\lambda_i > 0$ and $d^T \xi^i \le d^T v$, we obtain $d^T \xi^i = d^T v$, \ie $\xi^i \in F_d \setminus \{v\}$ for all $i = 1,\ldots,k$.

		We show by induction over $l = 1,\ldots,M$ that $\xi^i_j = v_j$ for all $i$ and all $j \le l$.
		For $l = 1$, we have $v_1 \ge \xi^i_1$ for all $i$ by~\eqref{eq:lex-largest}.
		Together with $v_1 = \sum_{i=1}^{k} \lambda_i \xi^i_1$ and $\lambda_i > 0$, this yields $\xi^i_1 = v_1$ for all $i$.
		Let the claim hold for some $l < M$.
		Then $\xi^i_j = v_j$ for all $i$ and all $j \le l$, so $v_{l+1} \ge \xi^i_{l+1}$ for all $i$ by~\eqref{eq:lex-largest}.
		Together with $v_{l+1} = \sum_{i=1}^{k} \lambda_i \xi^i_{l+1}$ and $\lambda_i > 0$, this yields $\xi^i_{l+1} = v_{l+1}$ for all $i$.
		For $l = M$, we obtain $\xi^i = v$ for all $i$, a contradiction to $\xi^i \in \UU \setminus \{v\}$.
		Hence $v \notin \conv(\UU \setminus \{v\})$ and $v$ is an extreme point of $\conv(\UU)$.

		\item As in Step~3a of BUILD, $\xi^*$ maximizes $\xi'^T d$ over the points $\xi' \in \mathcal{T}$ of undetermined status, where $d$ is the normal vector of a hyperplane separating $\xi$ from $\conv(\VV)$, \cf Step~\ref{step:membership-test}.
		Since the proof of Proposition~4 in \textcite{Dula1996} only requires such a hyperplane, $\xi^*$ is an extreme point of $\conv(\UU)$ if the maximizer is unique.
		Otherwise, this follows from the argument of (i) with $F_d$ replaced by the maximizers in $\mathcal{T}$, for which \textcite[Result~2]{Dula1996} state the result.
		Together with (i), $\VV \subseteq \ext(\conv(\UU))$ and thus $|\VV| \leq |\ext(\conv(\UU))|$ hold throughout Step~\ref{step:membership-test}.
		Each linear program removes exactly one point from $\mathcal{T}$, namely $\xi$ if $LP(\xi)$ is feasible and $\xi^*$ otherwise.
			Since $|\mathcal{T}| = |\UU| - |\VV_0|$ initially and Step~\ref{step:membership-test} stops once $\mathcal{T} = \emptyset$, exactly $|\UU| - |\VV_0|$ linear programs are solved, each with $|\VV|$ variables.
		Upon termination, every $\xi \in \UU \setminus \VV$ was removed with $\xi \in \conv(\VV)$, so $\conv(\VV) = \conv(\UU)$ and $\ext(\conv(\UU)) = \ext(\conv(\VV)) \subseteq \VV$, hence $\VV = \ext(\conv(\UU))$.
	\end{enumerate}
\end{proof}

Proposition~\ref{prop:frame-exact} transfers the correctness of BUILD \cite[Section~4]{Dula1996} to our modifications.
In our implementation, however, the membership tests are subject to the feasibility tolerance of the LP solver, so Proposition~\ref{prop:frame-exact} holds up to this tolerance.

\paragraph{Approximate frame identification}
Skipping Step~\ref{step:membership-test} yields the reduced set $\VV_0$.
By Proposition~\ref{prop:frame-exact}, $\VV_0$ contains only extreme points of $\conv(\UU)$, but the inclusion ${\conv(\VV_0) \subseteq \conv(\UU)}$ can be strict.
Since $\VV_0 \subseteq \UU$, the optimal value of $\scriptRRU{\VV_0}$ is a lower bound on that of $\scriptRRU{\UU}$.
Since drawing further directions only enlarges $\VV_0$, this bound can only improve.

\paragraph{Superset frame identification}
\label{sec:superset-frame}
A cheaper variant of Step~\ref{step:membership-test} tests every $\xi \in \UU \setminus \VV_0$ only against the fixed set $\VV_0$, \ie it solves $LP(\xi)$ with $\VV = \VV_0$ for every $\xi$ and never enlarges $\VV_0$.
It returns
\begin{align}
	\VV_1 \coloneq \VV_0 \cup \bigl\{\xi \in \UU \setminus \VV_0 \bigm| LP(\xi) \text{ is infeasible}\bigr\}. \label{eq:superset}
\end{align}
All these linear programs share one coefficient matrix with $|\VV_0|$ columns and differ only in their right-hand side.
Neither a separating hyperplane nor the maximizer $\xi^*$ is required.
In return, $\VV_1$ also contains points outside $\conv(\VV_0)$ that are no extreme points of $\conv(\UU)$, such as the point $\xi$ in Fig.~\ref{fig:lp-filtering-step2}.
Nevertheless, $\VV_1$ yields the same regret robust counterpart as $\UU$:

\needspace{7\baselineskip}
\begin{proposition}
\normalfont
	\label{prop:frame-superset}
	Let $\UU \subseteq \RR^M$ be finite and nonempty, and let $\VV_1$ be given by \eqref{eq:superset}.
	\begin{enumerate}
		\item $\ext(\conv(\UU)) \subseteq \VV_1 \subseteq \UU$ and $\conv(\VV_1) = \conv(\UU)$.
		\item If $f$ has affine uncertainty, $\scriptRRU{\VV_1}$ and $\scriptRRU{\UU}$ are identical.
		\item If $f$ has affine uncertainty and $f^*>0$, $\scriptRRrelU{\VV_1}$ and $\scriptRRrelU{\UU}$ are identical.
	\end{enumerate}
\end{proposition}
\begin{proof}
	\begin{enumerate}
		\item By construction, $\VV_0 \subseteq \VV_1 \subseteq \UU$.
		Let $v \in \ext(\conv(\UU)) \setminus \VV_0$.
		Then $v \notin \conv(\UU \setminus \{v\}) \supseteq \conv(\VV_0)$, so $LP(v)$ is infeasible and $v \in \VV_1$.
		Every $\xi \in \UU \setminus \VV_1$ has a feasible $LP(\xi)$, \ie $\xi \in \conv(\VV_0) \subseteq \conv(\VV_1)$.
		Hence $\UU \subseteq \conv(\VV_1)$, and with $\VV_1 \subseteq \UU$, $\conv(\VV_1) = \conv(\UU)$.
		\item By (i), $\conv(\VV_1) = \conv(\UU)$. By Proposition~\ref{prop:polyhedrons-rr}~(i), $\scriptRRU{\VV_1}$ is identical to $\scriptRRU{\conv(\VV_1)}$, and $\scriptRRU{\UU}$ is identical to $\scriptRRU{\conv(\UU)}$.
		\item As $\VV_1 \subseteq \UU$, $f^*>0$ holds on $\VV_1$ as well, so Proposition~\ref{prop:polyhedrons-rr}~(ii) applies to $\VV_1$ and to $\UU$, and the claim follows as in (ii).\qedhere
	\end{enumerate}
\end{proof}

\needspace{2\baselineskip}%
As for Proposition~\ref{prop:frame-exact}, the membership tests are subject to the feasibility tolerance of the LP solver, so Proposition~\ref{prop:frame-superset} holds up to this tolerance.
Table~\ref{tab:frame-variants} summarizes the three variants.

\begin{table}[t]
	\centering
	\caption{Reduced sets of the three frame identifications compared to the original uncertainty set $\UU$, \cf Propositions~\ref{prop:polyhedrons-rr}, \ref{prop:frame-exact} and \ref{prop:frame-superset}. The last column states whether $\scriptRRU{\cdot}$ over the respective set is identical to $\scriptRRU{\UU}$.}
	\label{tab:frame-variants}
	\begin{tabular}{llcc}
		\toprule
		Set & \begin{tabular}[b]{@{}l@{}}Frame\\ identification\end{tabular} & \begin{tabular}[b]{@{}c@{}}Set $=$\\ $\ext(\conv(\UU))$?\end{tabular} & \begin{tabular}[b]{@{}c@{}}Identical to\\ $\scriptRRU{\UU}$?\end{tabular} \\
		\midrule
		$\UU$ & none & no & yes \\
		\midrule
		$\VV = \ext(\conv(\UU))$ & exact & yes & yes \\
		$\VV_1 \supseteq \ext(\conv(\UU))$ & superset & no & yes \\
		$\VV_0 \subseteq \ext(\conv(\UU))$ & approximate & no & no, lower bound \\
		\bottomrule
	\end{tabular}
\end{table}

\paragraph{Stopping criterion}
\label{sec:stopping-criterion}
Maximizing and minimizing random linear functions over $\UU$, here via $d$ and $-d$, is an efficient approach to detect the frame of $\UU$ \cite{Damle2017}.
For $K \coloneq |\ext(\conv(\UU))|$, with probability at least $1 - \delta$, $\mathcal{O}\bigl(K \log(K/\delta)\bigr)$ draws suffice to detect all $K$ extreme points, where the constant depends on the geometry of $\conv(\UU)$ \cite[Corollary~2.4]{Damle2017}.
Unlike Damle and Sun, who fix the number of draws a priori or stop once a batch adds no new point \cite[Algorithms~1 and 3]{Damle2017}, we use this bound as a stopping rule with $K$ replaced by the current estimate $|\VV_0|$, \cf criterion~\eqref{eq:coupon-collector}.
Its factor $1/2$ approximates the smallest possible value of the normalized constant for large $K$, which is attained if all extreme points have normal cones of equal size.
Since additionally $|\VV_0| \leq K$, the criterion is optimistic, thus we interpret $\delta$ as a parameter controlling the number of draws rather than a certified failure probability.
Fig.~\ref{fig:lp-filtering-step1} illustrates why this bound exceeds $K$: nearby directions such as $d_1$ and $d_3$ may share the same maximizer $d_1^{+} = d_3^{+}$, and extreme points supported only by a narrow range of directions may remain undetected.

\paragraph{Complexity}
\label{sec:complexity}
Since $\UU$ is finite, evaluating $\arg\max_{\xi \in \UU} \xi^T d$ requires no LP, but only computing $\xi^T d$ for all $\xi \in \UU$.
For an entire batch, this is the matrix product $A D$, where $A \in \RR^{N \times M}$ has rows $\xi^T$, $\xi \in \UU$, and $D \in \RR^{M \times |\mathcal{D}|}$ has columns $d \in \mathcal{D}$.
A column-wise $\arg\max$ of $A D$ and of $-A D$ yields the maximizers of all directions in the batch, thus Step~\ref{step:random-direction-sampling} takes $\mathcal{O}(M N m)$ operations in total, where $m = \mathcal{O}(|\VV_0| \log(|\VV_0| / \delta))$ by criterion~\eqref{eq:coupon-collector}, up to the size of the last batch.
By Proposition~\ref{prop:frame-exact}, Step~\ref{step:membership-test} solves exactly $N - |\VV_0|$ linear programs, each with at most $K$ variables and $M + 1$ equality constraints, thus Step~\ref{step:membership-test} is polynomial in $N$ and $M$ if the linear programs are solved by a polynomial-time method, \eg an interior-point method.
As the number of linear programs decreases with $|\VV_0|$, Step~\ref{step:random-direction-sampling} also pays off for the exact frame identification: the points of $\VV_0$ require no membership test, and the larger $\VV_0$, the more redundant points are already discarded by their first test.
The superset frame identification also solves exactly $N - |\VV_0|$ linear programs, but each with only $|\VV_0| \leq K$ variables and the same coefficient matrix.
Its membership tests are therefore cheaper and independent of each other, at the cost of the larger reduced set $\VV_1$ in $\scriptRRU{\VV_1}$.

Replacing $\scriptRRU{\UU}$ by the preprocessing plus $\scriptRRU{\VV}$ can only pay off if $|\VV| \ll N$ and if the preprocessing takes less time than it saves.
Both depend on the data and on the underlying problem rather than being worst-case guarantees: if every point of $\UU$ is an extreme point, then $\VV = \UU$ and the preprocessing is pure overhead.

\subsection{Results}
For the exact and the superset frame identification and for QuickHull, the optimal worst-case regrets $z^*(\UU)$ and $z^*(\VV)$ as well as the regret robust solutions $x^{\scriptRR}$ and $x^{\scriptRRU{\VV}}$ coincide for every instance and both knapsack problems, which confirms Propositions~\ref{prop:frame-exact}, \ref{prop:frame-superset} and \ref{prop:polyhedrons-rr}, \cf Section~\ref{S-app:results-knapsack}.
Moreover, the exact frame identification and QuickHull return reduced sets of the same size on every instance for which QuickHull terminates, as expected from ${\VV = \ext(\conv(\UU))}$.
The superset $\VV_1$ is larger, \eg ${|\VV_1| = 50374}$ compared to ${|\VV| = 29268}$ on average for $M=10$ and $N=10^6$, \cf Tables~\ref{S-tab:knapsack-results-exact} and \ref{S-tab:knapsack-results-superset}.
For the approximate frame identification, no such guarantee holds, since $\VV_0$ need not contain all extreme scenarios $\ext(\conv(\UU))$.
Indeed, $\VV_0$ is considerably smaller, \eg ${|\VV_0| = 1800}$ for $M=10$ and $N=10^6$.
Nevertheless, $x^{\scriptRR}$ and $x^{\scriptRRU{\VV_0}}$ coincide for every instance, and $z^*(\VV_0)$ underestimates $z^*(\UU)$ in only $3$ of the $270$ solved problems, by $1.0\%$, $5.0\%$ and $9.3\%$.
This is an empirical observation. Only $z^*(\VV_0) \leq z^*(\UU)$ is guaranteed, since $\VV_0 \subseteq \UU$.

\needspace{2\baselineskip}%
The size $|\VV|$ of the reduced set decreases relative to $N$ for larger $N$ and increases with $M$.
For $M=2$, less than $0.2\%$ of the scenarios remain for every investigated $N$.
For $M=10$, $34\%$ remain for ${N=10^4}$, but only $2.9\%$ for ${N=10^6}$.
This is consistent with the intuition that, in low dimensions and for many scenarios, most scenarios are interior points of $\conv(\UU)$ and hence redundant for the regret evaluation.

\definecolor{okpurple}{HTML}{CC79A7}
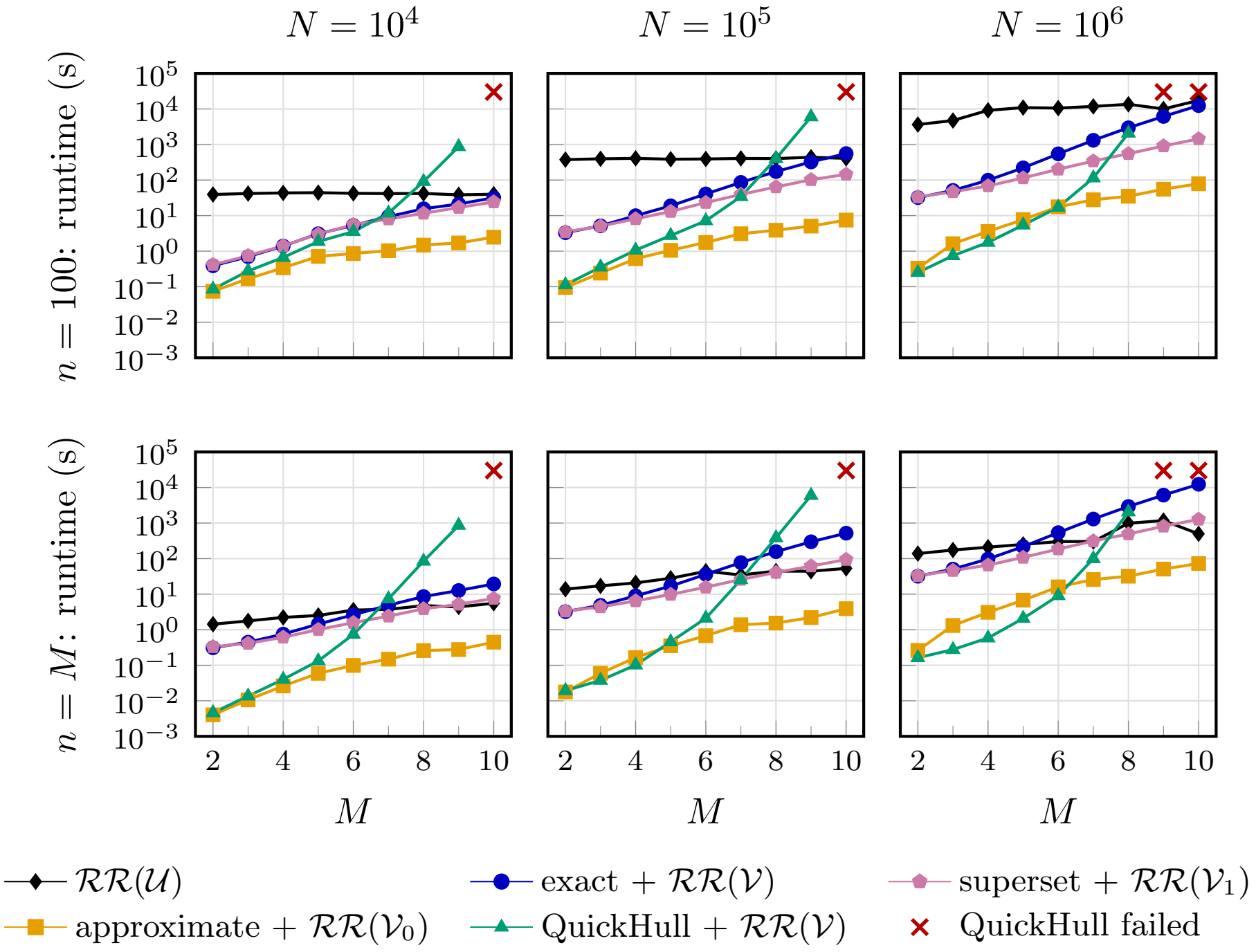
\begin{figure}[ht]
	\centering
	\begin{tikzpicture}
		\begin{groupplot}[
			group style={group size=3 by 2, horizontal sep=0.35cm, vertical sep=0.9cm,
				y descriptions at=edge left, x descriptions at=edge bottom},
			runtime panel, xlabel={$M$}, ymin=1e-3, ymax=1e5,
		]
			\nextgroupplot[title={$N=10^4$}, ylabel={$n=100$: runtime (s)},
				legend to name=leg:runtimes-total, legend columns=3, legend cell align=left]
			\addplot[black, mark=diamond*, select N=4] table[x=M, y=U_n100] {\runtimecsv{exact}};
			\addplot[darkblue, mark=*, select N=4] table[x=M, y=total_n100] {\runtimecsv{exact}};
			\addplot[okpurple, mark=pentagon*, select N=4] table[x=M, y=total_n100] {\runtimecsv{superset}};
			\addplot[okorange, mark=square*, select N=4] table[x=M, y=total_n100] {\runtimecsv{approx}};
			\addplot[okgreen, mark=triangle*, select N=4] table[x=M, y=total_n100] {\runtimecsv{quickhull}};
			\addplot[failed runs=4] table[x=M, y=total_n100] {\runtimecsv{quickhull}};
			\legend{$\scriptRRU{\UU}$, exact $+\ \scriptRRU{\VV}$, superset $+\ \scriptRRU{\VV_1}$,
				approximate $+\ \scriptRRU{\VV_0}$, QuickHull $+\ \scriptRRU{\VV}$, QuickHull failed}

			\nextgroupplot[title={$N=10^5$}]
			\addplot[black, mark=diamond*, select N=5] table[x=M, y=U_n100] {\runtimecsv{exact}};
			\addplot[darkblue, mark=*, select N=5] table[x=M, y=total_n100] {\runtimecsv{exact}};
			\addplot[okpurple, mark=pentagon*, select N=5] table[x=M, y=total_n100] {\runtimecsv{superset}};
			\addplot[okorange, mark=square*, select N=5] table[x=M, y=total_n100] {\runtimecsv{approx}};
			\addplot[okgreen, mark=triangle*, select N=5] table[x=M, y=total_n100] {\runtimecsv{quickhull}};
			\addplot[failed runs=5] table[x=M, y=total_n100] {\runtimecsv{quickhull}};

			\nextgroupplot[title={$N=10^6$}]
			\addplot[black, mark=diamond*, select N=6] table[x=M, y=U_n100] {\runtimecsv{exact}};
			\addplot[darkblue, mark=*, select N=6] table[x=M, y=total_n100] {\runtimecsv{exact}};
			\addplot[okpurple, mark=pentagon*, select N=6] table[x=M, y=total_n100] {\runtimecsv{superset}};
			\addplot[okorange, mark=square*, select N=6] table[x=M, y=total_n100] {\runtimecsv{approx}};
			\addplot[okgreen, mark=triangle*, select N=6] table[x=M, y=total_n100] {\runtimecsv{quickhull}};
			\addplot[failed runs=6] table[x=M, y=total_n100] {\runtimecsv{quickhull}};

			\nextgroupplot[ylabel={$n=M$: runtime (s)}]
			\addplot[black, mark=diamond*, select N=4] table[x=M, y=U_nM] {\runtimecsv{exact}};
			\addplot[darkblue, mark=*, select N=4] table[x=M, y=total_nM] {\runtimecsv{exact}};
			\addplot[okpurple, mark=pentagon*, select N=4] table[x=M, y=total_nM] {\runtimecsv{superset}};
			\addplot[okorange, mark=square*, select N=4] table[x=M, y=total_nM] {\runtimecsv{approx}};
			\addplot[okgreen, mark=triangle*, select N=4] table[x=M, y=total_nM] {\runtimecsv{quickhull}};
			\addplot[failed runs=4] table[x=M, y=total_nM] {\runtimecsv{quickhull}};

			\nextgroupplot
			\addplot[black, mark=diamond*, select N=5] table[x=M, y=U_nM] {\runtimecsv{exact}};
			\addplot[darkblue, mark=*, select N=5] table[x=M, y=total_nM] {\runtimecsv{exact}};
			\addplot[okpurple, mark=pentagon*, select N=5] table[x=M, y=total_nM] {\runtimecsv{superset}};
			\addplot[okorange, mark=square*, select N=5] table[x=M, y=total_nM] {\runtimecsv{approx}};
			\addplot[okgreen, mark=triangle*, select N=5] table[x=M, y=total_nM] {\runtimecsv{quickhull}};
			\addplot[failed runs=5] table[x=M, y=total_nM] {\runtimecsv{quickhull}};

			\nextgroupplot
			\addplot[black, mark=diamond*, select N=6] table[x=M, y=U_nM] {\runtimecsv{exact}};
			\addplot[darkblue, mark=*, select N=6] table[x=M, y=total_nM] {\runtimecsv{exact}};
			\addplot[okpurple, mark=pentagon*, select N=6] table[x=M, y=total_nM] {\runtimecsv{superset}};
			\addplot[okorange, mark=square*, select N=6] table[x=M, y=total_nM] {\runtimecsv{approx}};
			\addplot[okgreen, mark=triangle*, select N=6] table[x=M, y=total_nM] {\runtimecsv{quickhull}};
			\addplot[failed runs=6] table[x=M, y=total_nM] {\runtimecsv{quickhull}};
		\end{groupplot}
	\end{tikzpicture}

	\smallskip
	\pgfplotslegendfromname{leg:runtimes-total}
	\caption{Average runtimes of solving $\scriptRRU{\UU}$ directly compared to computing the reduced set and then solving the reduced problem, for the knapsack problem with $n=100$ items (top) and with $n=M$ items (bottom), $M=2,\ldots,10$ and $N\in\{10^4,10^5,10^6\}$. Both rows share the same uncertainty sets and reduced sets. Crosses mark combinations for which QuickHull exceeded the memory or the time limit. Logarithmic runtime axis.}
	\label{fig:runtimes-total}
\end{figure}
\definecolor{okpurple}{HTML}{CC79A7}
\begin{figure}[ht]
	\centering
	\begin{tikzpicture}
		\begin{groupplot}[
			group style={group size=3 by 1, horizontal sep=0.35cm, y descriptions at=edge left},
			runtime panel, xlabel={$M$}, ymin=1e-3, ymax=1e5,
			ylabel={preprocessing time (s)},
		]
			\nextgroupplot[title={$N=10^4$}, legend to name=leg:runtimes-preprocessing, legend columns=5, legend cell align=left]
			\addplot[darkblue, mark=*, select N=4] table[x=M, y=prep] {\runtimecsv{exact}};
			\addplot[okpurple, mark=pentagon*, select N=4] table[x=M, y=prep] {\runtimecsv{superset}};
			\addplot[okorange, mark=square*, select N=4] table[x=M, y=prep] {\runtimecsv{approx}};
			\addplot[okgreen, mark=triangle*, select N=4] table[x=M, y=prep] {\runtimecsv{quickhull}};
			\addplot[failed runs=4] table[x=M, y=prep] {\runtimecsv{quickhull}};
			\legend{exact, superset, approximate, QuickHull, QuickHull failed}

			\nextgroupplot[title={$N=10^5$}]
			\addplot[darkblue, mark=*, select N=5] table[x=M, y=prep] {\runtimecsv{exact}};
			\addplot[okpurple, mark=pentagon*, select N=5] table[x=M, y=prep] {\runtimecsv{superset}};
			\addplot[okorange, mark=square*, select N=5] table[x=M, y=prep] {\runtimecsv{approx}};
			\addplot[okgreen, mark=triangle*, select N=5] table[x=M, y=prep] {\runtimecsv{quickhull}};
			\addplot[failed runs=5] table[x=M, y=prep] {\runtimecsv{quickhull}};

			\nextgroupplot[title={$N=10^6$}]
			\addplot[darkblue, mark=*, select N=6] table[x=M, y=prep] {\runtimecsv{exact}};
			\addplot[okpurple, mark=pentagon*, select N=6] table[x=M, y=prep] {\runtimecsv{superset}};
			\addplot[okorange, mark=square*, select N=6] table[x=M, y=prep] {\runtimecsv{approx}};
			\addplot[okgreen, mark=triangle*, select N=6] table[x=M, y=prep] {\runtimecsv{quickhull}};
			\addplot[failed runs=6] table[x=M, y=prep] {\runtimecsv{quickhull}};
		\end{groupplot}
	\end{tikzpicture}

	\smallskip
	\pgfplotslegendfromname{leg:runtimes-preprocessing}
	\caption{Average preprocessing times for computing the reduced set with the exact, the superset and the approximate frame identification, \cf Section~\ref{sec:lp-filtering}, and with QuickHull \cite{Barber1996}, for $M=2,\ldots,10$ and $N\in\{10^4,10^5,10^6\}$. The preprocessing is the same for both knapsack problems. Crosses mark combinations for which QuickHull exceeded the memory or the time limit. Logarithmic runtime axis.}
	\label{fig:runtimes-preprocessing}
\end{figure}
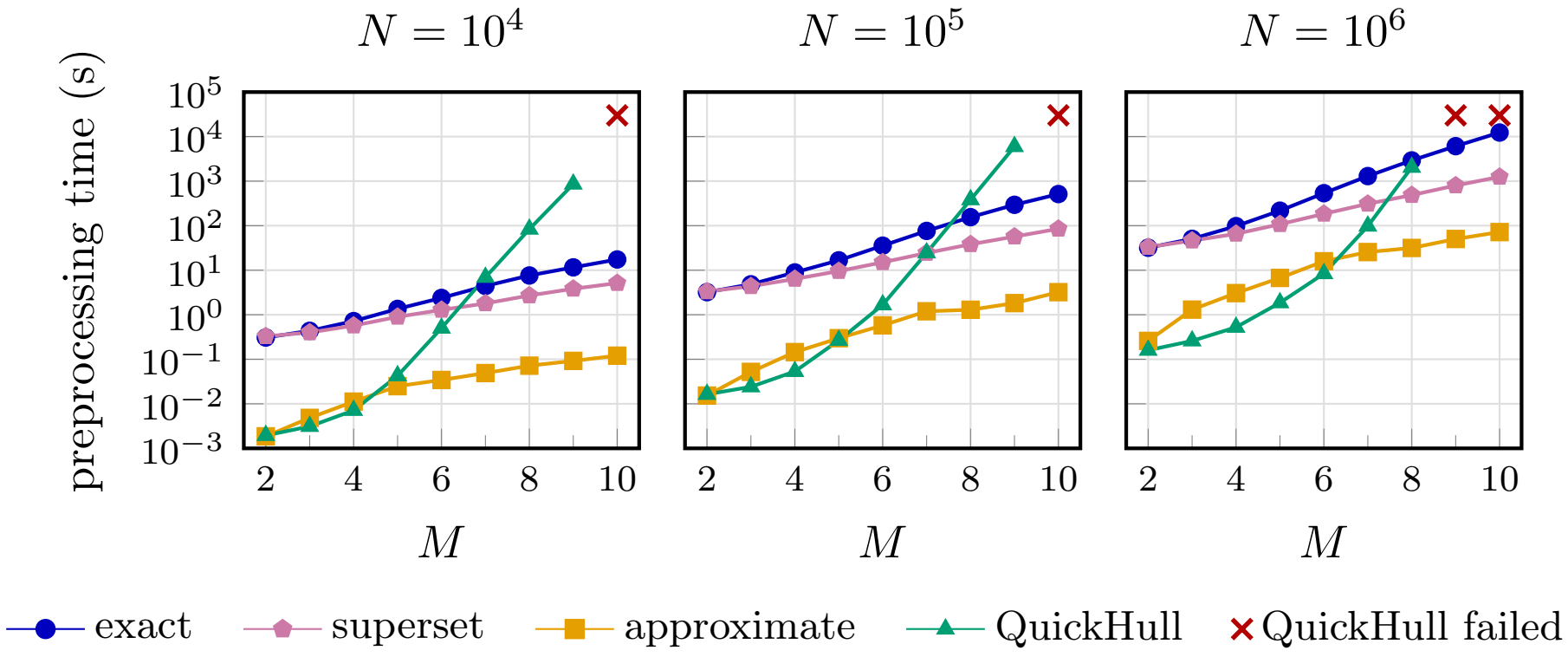
Solving $\scriptRRU{\UU}$ for $n=100$ items takes about $40$\,s for $N=10^4$, $400$\,s for $N=10^5$ and up to about $17400$\,s on average for $N=10^6$, \cf Table~\ref{S-tab:knapsack-results-baseline}.
For $n=M$ items, it takes at most about $1200$\,s on average, since each of the $N$ knapsack problems for $f^*$ and each constraint of $\scriptRRU{\UU}$ involves only $M$ items.
Solving $\scriptRRU{\VV}$ instead takes at most $36\%$ of this time for $\VV = \ext(\conv(\UU))$, $48\%$ for $\VV_1$ and $6\%$ for $\VV_0$.

Whether the reduction pays off once the preprocessing time is added depends on the method, on $M$ and on $n$, \cf Fig.~\ref{fig:runtimes-total}.
For $n=100$, the approximate and the superset frame identification pay off for every combination, and the exact variant for all but $M=10$ with $N=10^5$.
The speedup decreases with $M$, as more scenarios remain and preprocessing becomes costlier, \eg for $N=10^6$ from about $11000\times$ ($M=2$) to $220\times$ ($M=10$) for the approximate, from over $100\times$ ($M\leq4$) to $12\times$ for the superset and from about $110\times$ to $1.4\times$ for the exact variant.
QuickHull achieves the largest speedup, about $14500\times$ for $M=2$, but no longer pays off for $M=8$ with $N=10^4$ and $M=9$ with $N\leq10^5$, and fails for larger instances, \cf Fig.~\ref{fig:runtimes-preprocessing}.
For $n=M$, the speedups are smaller by a factor of up to $43$, as the preprocessing is the same but $\scriptRRU{\UU}$ is cheaper, and only the approximate variant pays off for every combination.
For $n=100$, the speedup tends to increase with $N$, as $|\VV|/N$ decreases.

For $M\leq6$, QuickHull computes $\ext(\conv(\UU))$ fastest, in less than $9$\,s even for $N=10^6$, \cf Fig.~\ref{fig:runtimes-preprocessing}.
However, its preprocessing time grows much faster with $M$ than that of our frame identifications, and for $M=9$ with $N=10^6$ and for $M=10$, it exceeds the memory limit of $60$\,GB or the time limit of $35$\,h, \cf Table~\ref{S-tab:knapsack-results-quickhull}.
The exact frame identification is faster than QuickHull for $M\geq8$ except one combination, but its preprocessing time grows strongly with $N$, up to about $12300$\,s for $M=10$ and $N=10^6$, since Step~\ref{step:membership-test} solves $N - |\VV_0|$ linear programs sequentially, each with up to $K$ variables, \cf Section~\ref{sec:complexity}.
The superset frame identification solves the same number of linear programs with the fixed coefficient matrix of $\VV_0$ and is up to $9.9$ times faster, which outweighs its larger reduced set, as the speedups above show.
The approximate frame identification reduces the preprocessing time compared to the exact variant by a factor between $32$ and $210$.
We revisit the resulting trade-off between exactness and speed in Section~\ref{sec:discussion}.

\section{Discussion and outlook}\label{sec:discussion}
In this work, we establish exact transformation results for minmax regret robust optimization under affine uncertainty, which concerns only the uncertainty argument $\xi$ and requires no geometric assumption on $f(\cdot, \xi)$.
For the regret, and for the relative regret if $f^* > 0$, the worst case over a polytope is attained at its generators, and the worst case over an arbitrary uncertainty set $\UU$ coincides with the one over every $\VV \subseteq \UU$ with $\conv(\VV) = \conv(\UU)$, which together yield a two-step reduction of $\UU$ to $\ext(\conv(\UU))$.
Both transformations preserve the optimal value and every optimal solution of the (relative) regret robust problem.

The proofs rest on the affinity of $f(x,\cdot)$ and the induced concavity of the optimal value function~$f^*$ to obtain quasiconvexity of both the regret and the relative regret function.
Future research could investigate whether the affine uncertainty assumption can be relaxed to broader function classes, such as certain quadratic or conic formulations, that still preserve the (quasi)convexity of the (relative) regret function.
Beyond this, problem classes where exact finite reductions are infeasible motivate $(1+\varepsilon)$-approximations with guaranteed performance bounds.

In practice, the uncertainty set is estimated and naturally not exactly the true uncertainty, so insisting on an exact $\ext(\conv(\UU))$ may be unnecessarily conservative, and allowing some approximation tolerance in the preprocessing step could yield further speedups.
A promising direction to construct $\UU$ without relying on explicit estimation is a sensitivity-analysis-based approach to model $\UU$ from historical realizations of past decision performances. 

This paper focuses on exact reduction results, so our main theoretical approach relies on exact algorithms. 
The approximate frame identification investigated computationally in Section~\ref{sec:computational-study} shows that relaxing exactness in the preprocessing step can substantially reduce preprocessing time, though without the theoretical guarantees that the exact methods provide.
In our experiment, it nevertheless found the regret robust solution in every instance.
Future research could investigate whether such approximate preprocessing schemes can be equipped with formal performance guarantees, and whether better algorithms exist for specific problem structures, to make the use of $\VV$ even more advantageous.

While QuickHull is the fastest exact method in low dimensions, the superset frame identification offers the best trade-off among the exact methods in our experiment for larger $M$.
It preserves the optimal value and all optimal solutions, terminates for all investigated dimensions up to $M=10$, unlike QuickHull, and pays off for every investigated instance size of the knapsack problem with $100$ items.
Its sequential membership tests still dominate its runtime for large $M$ and $N$, so faster exact algorithms for the frame problem would directly increase the benefit of the reduction.
Moreover, the preprocessing time depends only on $\UU$, whereas the time saved by the reduction depends on the underlying problem, as the larger speedups for $100$ items than for $M$ items show.
For problems with more expensive evaluations of $f^*$ or a larger decision space, every removed scenario saves even more time, so we expect the reduction to pay off for a wider range of instances.

\section*{Data availability}
The code and the raw results of the computational experiment are publicly available \cite{CodeRepository}.

\section*{Declaration of generative AI and AI-assisted technologies in the manuscript preparation process}
During the preparation of this work, the authors used Claude Sonnet 5 and Claude Opus 5.5 (Anthropic) to support the implementation of the computational experiment and the rendering of result tables, to assist in adapting procedure BUILD \cite{Dula1996} for Step~\ref{step:membership-test}, to draft parts of the text in Section~\ref{sec:lp-filtering}, and to refine the language of the manuscript.
The research ideas, design, and evaluation were author-driven.
After using these tools, the authors reviewed and edited the content as needed and take full responsibility for the content of the publication.

\needspace{6\baselineskip}%
\section*{CRediT authorship contribution statement}
\textbf{Yannick Becker:} Conceptualization, Methodology, Software, Formal analysis, Investigation, Data curation, Visualization, Writing~\mbox{--}~original draft, Writing~\mbox{--}~review \& editing.\\
\textbf{Pascal Halffmann:} Conceptualization, Methodology, Supervision, Writing~\mbox{--}~review \& editing.\\
\textbf{Anita Schöbel:} Conceptualization, Methodology, Supervision, Writing~\mbox{--}~review \& editing.

\section*{Funding}
This research did not receive any specific grant from funding agencies in the public, commercial, or not-for-profit sectors.

\section*{Declaration of competing interest}
The authors declare that they have no known competing financial interests or personal relationships that could have appeared to influence the work reported in this paper.

\printbibliography

\end{document}